\documentclass[11pt]{article}
\usepackage[margin=1in]{geometry}
\usepackage{amsmath,amssymb,amsthm,mathtools,mathrsfs,bm}
\usepackage{booktabs,array,enumitem,microtype,lastpage,graphicx}
\usepackage[table]{xcolor}
\definecolor{ourgray}{gray}{0.93}
\usepackage[authoryear,round]{natbib}
\usepackage{fontspec,unicode-math}
\usepackage{hyperref}
\hypersetup{colorlinks=true,linkcolor=blue!55!black,
 pdfauthor={Junchi Yang},
 pdftitle={Boosting Your Confidence with Gradient Clipping under Heavy-Tailed Noise},pdflang={en-US}}
\makeatletter
\renewcommand{\hyper@natlinkstart}[1]{}
\renewcommand{\hyper@natlinkend}{}
\renewcommand{\hyper@natlinkbreak}[2]{#1}
\makeatother
\setlist{itemsep=0.25em,topsep=0.4em}
\setlist[enumerate]{leftmargin=2.2em}
\setlist[itemize]{leftmargin=1.8em}
\allowdisplaybreaks[1]
\theoremstyle{plain}
\newtheorem{theorem}{Theorem}
\newtheorem{lemma}[theorem]{Lemma}
\newtheorem{selectorlemma}{Lemma}[subsection]

\newtheorem{corollary}[theorem]{Corollary}
\theoremstyle{definition}

\newtheorem{remark}[theorem]{Remark}
\newtheorem{assumption}{Assumption}
\numberwithin{theorem}{section}
\newcommand{\cP}{\mathcal{P}}

\title{Boosting Your Confidence with Gradient Clipping\\under Heavy-Tailed Noise}
\author{Junchi Yang\thanks{Also affiliated with Shenzhen Research Institute of Big Data and Shenzhen International Center for Industrial and Applied Mathematics.}\\[3pt]
\normalsize The Chinese University of Hong Kong, Shenzhen\\[2pt]
\footnotesize\texttt{yangjunchi@cuhk.edu.cn}}
\date{}
\begin{document}
\maketitle

\begin{abstract}
A small average gradient norm along an optimization trajectory gives little guidance on which iterate to return. For smooth nonconvex objectives, we give high-probability guarantees for clipped stochastic gradient descent when the noise has a bounded conditional $p$th central moment, $1<p\le2$. With known $p$, clipping one gradient per update bounds the average squared gradient norm by $O(T^{-2(p-1)/(3p-2)})$ at fixed confidence. The stepsize and threshold depend only on $p$ and the query budget $T$. Verification with fresh samples identifies an iterate at the corresponding gradient-norm rate. Two further methods select an iterate during training. The first clips a robust estimate formed from a sliding window of batch means and stores one vector per batch in the window. The second decreases the batch size and checks an iterate with a fresh large batch whenever the preliminary gradient norm halves. Without knowing $p$, it returns an iterate with gradient norm $\widetilde O(T^{-(p-1)/(3p-2)})$ at fixed confidence.
\end{abstract}

\section{Introduction}
In smooth nonconvex optimization, an algorithm often has to return a point with a small gradient using only noisy gradient observations. A classical analysis of stochastic gradient descent (SGD) assumes that the noise has bounded variance \citep{ghadimi}. Under this assumption, finding a point whose expected gradient norm is at most $\epsilon$ takes $O(\epsilon^{-4})$ stochastic gradient evaluations for fixed problem parameters. This dependence on accuracy is sharp in the standard stochastic first-order oracle model \citep{arjevani}.

The variance assumption can be difficult to justify from training data. For example, \citet{zhangattention} observed occasional large deviations of minibatch gradients during BERT training. Tail-index estimates across several neural network architectures also suggest that gradient noise can have heavy tails \citep{simsekli}. These observations motivate a model in which the stochastic gradient $g$ is unbiased and satisfies
\[
 \mathbb E\!\left[\|g-\nabla f(x)\|^p\right]
 \le \sigma_p^p,\qquad 1<p\le2 .
\]
This model includes finite variance at $p=2$ and permits infinite variance for $p<2$. A growing literature studies how clipping, momentum and normalization control the effect of rare large gradients under such moment bounds \citep{zhangattention,cutkosky,nguyen,hubler,liu}.

For a budget of $T$ stochastic gradients, the optimal gradient-norm rate with a known tail index is $T^{-(p-1)/(3p-2)}$ \citep{zhangattention,liu}. The tail index controls the trade-off between the bias introduced by clipping and the variability of the clipped gradient. An algorithm tuned to this trade-off may also require the smoothness constant, the noise scale or the initial objective gap \citep{nguyen}. In practice, however, even the tail index $p$ itself may be unknown. In this setting, existing methods achieve only a slower rate
\citep{liu}.

A separate challenge is to obtain a high-probability stationarity
guarantee for a single output iterate. Even if a bound on the
average squared gradient norm along a trajectory holds with
arbitrarily high probability, a uniformly sampled iterate may
still fail to attain comparable accuracy with constant probability.
To address this issue, one can evaluate candidate iterates using
fresh stochastic gradients \citep{ghadimi} or leverage information
collected during training, such as the momentum norm in
\citet{cutkosky}. Under heavy-tailed noise, the cost of obtaining
reliable estimates for candidate selection must be accounted for
in the overall sample budget.

Gradient clipping controls large updates in recurrent networks \citep{pascanu} and attention models \citep{zhangattention}. It preserves a gradient below the threshold and rescales larger gradients. Normalization rescales every nonzero gradient to unit norm.  In the parameter-free setting, \citet{hubler} analyze normalized
SGD and establish a lower bound for the class of schedules they
consider. For clipped methods, the choice of the clipping threshold
poses an additional challenge, as a fixed threshold can introduce
a persistent bias \citep{koloskova,nekrasova}. These observations
motivate the following question.

\begin{quote}
	\itshape
	Can a clipped method match the optimal rate with high
	probability for a single output iterate, without prior knowledge
	of the tail index or the problem constants?
\end{quote}

\paragraph{Contributions.}
We give three high-probability guarantees for a single output iterate.
None of the methods requires the smoothness constant, the initial objective gap or the noise scale.
\begin{enumerate}
\item \emph{Verification after one run (Section~\ref{sec:base}).}
For known $p$, single-sample clipped SGD attains the rate $O(T^{-2(p-1)/(3p-2)})$
for the average squared gradient norm. We sample iterates from this trajectory
and verify them using $O(T^{p/(3p-2)})$ additional gradients at fixed confidence.
The selected iterate attains the optimal gradient-norm rate.
\item \emph{Selection during training (Section~\ref{sec:streaming-mom}).}
A sliding window of batch means provides both an update direction and a score
for each candidate. With known $p$, randomized selection attains the optimal
rate without additional gradient queries.
\item \emph{Adaptation to unknown $p$ (Section~\ref{sec:adaptive-trajectory}).}
We decrease the batch size along one trajectory and check candidate points
when the preliminary gradient norm halves. Using the initial batch size for
each check makes the scores comparable across iterations. The output attains
the optimal rate up to logarithmic factors.
\end{enumerate}
Table~\ref{tab:rates} compares these guarantees with prior work at the same query budget.

\paragraph{Concurrent work.}
\citet{jiang} combines momentum estimates with and without variance
reduction to adapt to unknown tail indices. The resulting guarantee
bounds $\mathbb E\|\nabla f(\widehat x)\|^2$.
SPECTRA \citep{spectra} uses restarts and sequential tests on fresh
samples to certify a prescribed proximal-gradient tolerance under bounded
noise or a norm-sub-Gaussian condition. Under symmetric noise,
\citet{vukovic} clip the medoid of block means and bound the average
squared gradient norm with high probability.
For a fixed query budget, Theorem~\ref{thm:adaptive-trajectory} bounds
$\|\nabla f(\widehat x)\|$ with high probability even when the noise
is asymmetric and $p$ is unknown.

\begingroup
\setlength{\intextsep}{8pt}
\begin{table}[!htp]
\centering
\caption{Stationarity guarantees for smooth nonconvex objectives under heavy-tailed noise. Here $T$ counts individual gradient queries across all batches, restarts and verification steps.}
\label{tab:rates}
\small
\vspace{2pt}
\setlength{\tabcolsep}{.00875\linewidth}
\renewcommand{\arraystretch}{1.04}
\newcommand{\methodrow}[2]{#1\par{\footnotesize #2}}
\newcommand{\avgnorm}{\frac1K\sum_{t<K}\|\nabla f(x_t)\|}
\newcommand{\avgsquare}{\frac1K\sum_{t<K}\|\nabla f(x_t)\|^2}
\newcommand{\expnorm}{\frac1K\sum_{t<K}\mathbb E\|\nabla f(x_t)\|}
\newcommand{\outnorm}{\|\nabla f(\widehat x)\|}
\begin{tabular}{>{\raggedright\arraybackslash}m{.35\linewidth}
 >{\centering\arraybackslash}m{.13\linewidth}
 >{\centering\arraybackslash}m{.19\linewidth}
 >{\centering\arraybackslash}m{.26\linewidth}}
\toprule
\rowcolor{ourgray}\textbf{Method} & \textbf{Tail info} & \textbf{Rate} & \textbf{Output quantity}\\
\midrule
\multicolumn{4}{l}{\emph{Prior work, in expectation}}\\\addlinespace[3pt]
\methodrow{NSGD with momentum}{\citet[Thm.~3.2]{liu}}
 & $p$ known & $O(T^{-(p-1)/(3p-2)})$ & $\expnorm$\\\addlinespace[2pt]
\methodrow{NSGD with momentum}{\citet[Thm.~3.6]{liu}}
 & $p$ unknown & $O(T^{-(p-1)/(2p)})$ & $\expnorm$\\\addlinespace[2pt]
\methodrow{Minibatch NSGD}{\citet[Prop.~1]{hubler}}
 & $p$ unknown & $O(T^{-(p-1)/(2p)})$ & $\expnorm$\\\addlinespace[2pt]
\methodrow{LongTails (NSGD with momentum)}{\citet{longtails}}
 & $p$ unknown & $\widetilde O(T^{-(p-1)/(3p-2)})$ & $\mathbb E\outnorm$\\\addlinespace[2pt]
\methodrow{Adaptive momentum}{\citet[Cor.~1]{jiang}}
 & $p$ unknown & $O(T^{-2(p-1)/(3p-2)})$ & $\mathbb E\outnorm^2$\\
\midrule
\multicolumn{4}{l}{\emph{Prior work, with probability at least $1-\delta$}}\\\addlinespace[3pt]
\methodrow{Clipped SGD}{\citet[Thm.~3.1]{nguyen}}
 & $p$ known & $O(T^{-2(p-1)/(3p-2)})$ & $\avgsquare$\\\addlinespace[2pt]
\methodrow{Minibatch NSGD}{\citet[Cor.~5]{hubler}}
 & $p$ known & $O(T^{-(p-1)/(3p-2)})$ & $\avgnorm$\\\addlinespace[2pt]
\methodrow{NSGD with clipping and momentum}{\citet[Thm.~3]{cutkosky}}
 & $p$ known & $\widetilde O(T^{-(p-1)/(3p-2)})$ & $\outnorm$\\
\midrule
\multicolumn{4}{l}{\emph{This paper, with probability at least $1-\delta$}}\\\addlinespace[3pt]
\methodrow{Single-sample clipped SGD}{Theorem~\ref{th:known}}
 & $p$ known & $O(T^{-2(p-1)/(3p-2)})$ & $\avgsquare$\\\addlinespace[2pt]
\methodrow{Clipped SGD with verification}{Corollary~\ref{cor:known-verify}}
 & $p$ known & $O(T^{-(p-1)/(3p-2)})$ & $\outnorm$\\\addlinespace[2pt]
\methodrow{Sliding window of batch means}{Theorem~\ref{th:stream}}
 & $p$ known & $O(T^{-(p-1)/(3p-2)})$ & $\avgnorm,\ \outnorm$\\\addlinespace[2pt]
\methodrow{Sliding window of batch means}{Corollary~\ref{cor:stream-unknown}}
 & $p$ unknown & $O(T^{-(p-1)/(2p)})$ & $\avgnorm,\ \outnorm$\\\addlinespace[2pt]
\methodrow{Decreasing batches}{Theorem~\ref{thm:adaptive-trajectory}}
 & $p$ unknown & $\widetilde O(T^{-(p-1)/(3p-2)})$ & $\outnorm$\\
\bottomrule
\end{tabular}
\par\medskip
\begin{minipage}{\linewidth}
\footnotesize
NSGD denotes normalized SGD. Tail info indicates whether tuning uses $p$.
$K$ counts updates and $\widehat x$ is a returned point. Paired bounds hold on the same event. We fix the problem parameters and confidence level. The notation $\widetilde O$ hides logarithmic factors in $T$.

\smallskip
 \citet{cutkosky} assume a bounded $p$th moment of the stochastic gradient itself. The LongTails result uses i.i.d.\ samples, a parameter grid and fresh validation data.
Adaptive momentum uses one gradient per sample and requires an upper bound on the initial objective gap.
\end{minipage}
\end{table}
\endgroup
\clearpage

\subsection{Literature review}
\paragraph{Stationarity guarantees for clipped and normalized methods.} In smooth convex optimization, \citet{gdg} prove a high-probability function-value bound for the arithmetic average of a clipped-SGD trajectory under finite variance. Convexity relates that average point to the average objective value. In smooth nonconvex optimization, \citet{cutkosky} identify an iterate after a burn-in by minimizing the observed momentum norm. Their high-probability gradient bound has exponent $(p-1)/(3p-2)$ under a uniform $p$th moment bound on the stochastic gradient and $p$-dependent tuning. 

\paragraph{Clipping thresholds.} Under heavy-tailed noise, \citet[Theorem~3.1]{nguyen} bound the trajectory average of squared gradient norms. Their stepsize and threshold use the smoothness constant, the noise scale, the initial objective gap and the confidence level. Theorem~\ref{th:known} obtains the same exponent for the same criterion with a schedule depending only on $p$ and $T$. Other analyses quantify clipping bias \citep{koloskova}, allow weaker smoothness assumptions \citep{an}, or treat arbitrary clipping levels under stepsize conditions \citep{khah}.

\paragraph{Tuning with an unknown tail index.} \citet{liu} obtain $O(T^{-(p-1)/(2p)})$ for the expected average gradient norm with normalized SGD, momentum and one sample per update when $p$ is unknown. They ask whether the known-$p$ power can be attained without knowing $p$. \citet{hubler} establish a parameter-free sample-complexity bound for normalized SGD, a lower bound for the schedules they analyze, and high-probability results. The LongTails library \citep{longtails} gives a parameter-free guarantee for the expected gradient norm of a returned point. It runs normalized SGD with momentum over a grid of stepsizes and momentum parameters, then compares the candidates using fresh gradient samples. This recovers the known-$p$ exponent up to logarithmic factors.

\paragraph{Confidence amplification and point selection.} Majority-based confidence amplification dates back to \citet[p.~243]{ny}. The metric-space selector of \citet[Algorithm~2]{hsu} underlies our vector estimates. \citet{minsker} proves concentration for geometric medians of independent estimators, and \citet{minsker23} refines deviation constants for scalar mean estimation. To score a fixed candidate we take a scalar median of the norms of block means. To compute an update direction we retain the block means as vectors. \citet{ghadimi} evaluate nonconvex candidates with fresh gradients, \citet{holland} studies robust loss-based validation, and \citet{attia} analyze parameter search for stochastic optimization.

\paragraph{Block sampling and aggregation.} \citet{puchkin} combine smoothed median-of-means estimation with clipping under structured noise. \citet{elbajdali} study median-of-means gradients for clipped optimization under structured heavy tails. \citet{vukovic} form all blocks at the current iterate and select the observed block mean with the smallest sum of distances to its peers. Their clipped method gives nonconvex high-probability guarantees under centrally symmetric noise. Our selection criterion is the radius of the smallest ball covering a strict majority. In Section~\ref{sec:streaming-mom}, each batch contains samples from a single iterate. The selector combines batch means from consecutive iterates. \citet{schaipp} study tracking gradient medians and analyze medians computed from multiple samples at a point. Here smoothness controls how the conditional mean gradient changes across a window.

\section{Problem setting and assumptions}\label{sec:setting}

We minimize $f:\mathbb R^d\to\mathbb R$ starting at $x_0$. Throughout, $\|\cdot\|$ is the Euclidean norm and $\langle\cdot,\cdot\rangle$ its inner product.
\begin{assumption}[Smoothness and lower bound]
The objective is differentiable and $f_\star=\inf_{x\in\mathbb R^d} f(x)>-\infty$. For some $L>0$ and all $x,y\in\mathbb R^d$,
\[
  \|\nabla f(x)-\nabla f(y)\|\le L\|x-y\|.
\]
Write $\Delta=f(x_0)-f_\star$ for the initial objective gap.
\end{assumption}
\begin{assumption}[Conditional noise moment]
At each oracle call the query point $x$ is determined by the history $\mathcal F$ before that call. The oracle returns $g=\nabla f(x)+\xi$, where, for some $1<p\le2$,
\begin{equation}
 \mathbb E[\xi\mid\mathcal F]=0,\qquad
 \mathbb E[\|\xi\|^p\mid\mathcal F]\le\sigma_p^p .
 \label{ass}
\end{equation}
This condition also holds at repeated queries and at each call inside a block.
\end{assumption}
The noise can be asymmetric and, for $p<2$, can have infinite variance. We write $\mathbb E_t$ for expectation conditional on the history before the sample at time $t$. If an update uses several queries, we condition on the history preceding the particular block or sample indicated in the proof.  We will  use $0<\delta<1$ for the allowed failure probability.

\paragraph{Budget and stationarity criteria.}
$T$ counts the total gradient queries and $K$ counts the number of updates. We distinguish the trajectory average of gradient norms, the trajectory average of squared norms, and the gradient norm of an identified output point $\widehat x$. A small trajectory average implies that at least one queried point has a small gradient. Returning such a point requires a selection rule.

\subsection{Euclidean projection and clipped updates}
For $\tau>0$, let $\cP_\tau$ denote Euclidean projection onto the closed Euclidean ball of radius $\tau$ centered at zero. Its explicit formula is
\begin{equation}\label{eq:projection}
 \cP_\tau(u)
 =\underset{\|z\|\le\tau}{\operatorname{argmin}}\;\frac12\|z-u\|^2
 =\frac{u}{\max\{1,\|u\|/\tau\}} .
\end{equation}
For a gradient estimate $h_t$, a stepsize $\alpha_t>0$, and a threshold $\tau_t>0$, we use the update
\begin{equation}\label{alg:b}
 x_{t+1}=x_t-\alpha_t\cP_{\tau_t}(h_t)
        =x_t-\alpha_t\frac{h_t}{\max\{1,\|h_t\|/\tau_t\}} .
\end{equation}
The displacement, $x_{t+1} - x_t$, has norm at most $\alpha_t\tau_t$. Section~\ref{sec:base} uses a fresh stochastic gradient as $h_t$. Sections~\ref{sec:streaming-mom} and~\ref{sec:adaptive-trajectory} construct robust vector estimates.

\section{Clipped stochastic gradient descent}\label{sec:base}

At iteration $t$, query the oracle once at $x_t$ to obtain
\[
 g_t=\nabla f(x_t)+\xi_t,\qquad
 \mathbb E_t\xi_t=0,\qquad \mathbb E_t\|\xi_t\|^p\le\sigma_p^p .
\]
Use $h_t=g_t$ in \eqref{alg:b}. With a constant stepsize $\alpha$ and clipping threshold $\tau$, the update of clipped stochastic gradient descent (SGD) is
\[
 x_{t+1}=x_t-\alpha\cP_{\tau}(g_t)
        =x_t-\alpha\frac{g_t}{\max\{1,\|g_t\|/\tau\}},
 \qquad 0\le t<T .
\]
Thus $T$ updates cost $T$ oracle calls, and every step has length at most $\alpha\tau$.

\begin{theorem}[Clipped SGD with known $p$]\label{th:known}
Suppose $p$ is known. For a budget of $T\ge1$ stochastic gradients, choose
\[
 \alpha=T^{-p/(3p-2)},\qquad \tau=T^{1/(3p-2)} .
\]
For every $0<\delta<1$, with probability at least $1-\delta$,
\begin{equation}\label{eq:known-square}
 \frac1T\sum_{t=0}^{T-1}\|\nabla f(x_t)\|^2
 \le C\bigl(1+\log^3(4/\delta)\bigr)T^{-2(p-1)/(3p-2)} .
\end{equation}
Here $C$ depends only on $p,L,\Delta,\sigma_p$.
\end{theorem}

The stepsize and clipping threshold in Theorem~\ref{th:known}
depend only on the tail index $p$ and the horizon $T$, without
requiring knowledge of the smoothness constant $L$, the noise
scale $\sigma_p$, or the initial objective gap $\Delta$.
The dependence on $T$ in \eqref{eq:known-square} matches the
optimal rate established by existing lower bounds
\citep{zhangattention,liu}, while the dependence on the inverse
failure probability $1/\delta$ is polylogarithmic.
In Section~\ref{sec:verification}, we leverage
\eqref{eq:known-square} to identify a single iterate with a small
gradient norm with high probability using fresh gradient samples.

\begin{theorem}[Clipped SGD with unknown $p$]\label{th:unknown}
Fix $T\ge1$ and $0<\delta<1$. Choose $b$ before sampling, without using
$p$, and set $\tau=T^b$. For each of the following choices, the stated
bound holds with probability at least $1-\delta$.
\begin{subequations}
\begin{enumerate}[label=\textup{(\roman*)}]
\item For $1/4\le b\le1$ and $\alpha=T^{-(1+2b)/3}$,
\begin{equation}\label{eq:grid-rate}
 \frac1T\sum_{t=0}^{T-1}\|\nabla f(x_t)\|^2
 \le C\bigl(1+\log^3(4/\delta)\bigr)
 T^{-2\min\{(1-b)/3,\,b(p-1)\}} .
\end{equation}
\item For $1/4\le b\le1/2$ and $\alpha=T^{-1/2}$,
\begin{equation}\label{eq:fixed-rate}
 \frac1T\sum_{t=0}^{T-1}\|\nabla f(x_t)\|^2
 \le C\bigl(1+\log^3(4/\delta)\bigr)
 T^{-2\min\{b(p-1),\,1/4-b(2-p)/2\}} .
\end{equation}
\end{enumerate}
\end{subequations}
In both bounds, $C$ depends only on $p,L,\Delta,\sigma_p$.
\end{theorem}

The proof is in Appendix~\ref{app:proof-unknown}.
When $b$ is chosen without knowing $p$, the rates are generally slower than
in Theorem~\ref{th:known}. For example, at $b=1/3$ the exponents of $1/T$
in \eqref{eq:grid-rate} and \eqref{eq:fixed-rate} are
\mbox{$2\min\{2/9,(p-1)/3\}$} and \mbox{$2\min\{(p-1)/3,(2p-1)/12\}$},
respectively. At $p=2$, the second schedule matches the exponent $1/2$
in \eqref{eq:known-square} for every $b\in[1/4,1/2]$.

\subsection{A descent bound for an arbitrary threshold}\label{sec:base-descent}

For any $v\in\mathbb R^d$ with $s=\|v\|$, the projection formula
\eqref{eq:projection} gives
\[
 \langle v,\cP_\tau(v)\rangle
 =\frac{s^2}{\max\{1,s/\tau\}}
 =s\min\{s,\tau\}=:Q(s).
\]
Thus $Q(s)=s^2$ for $s\le\tau$ and $Q(s)=\tau s$ for $s>\tau$.

\begin{theorem}[Joint finite-sample bounds]\label{th:B}
Fix $T\ge1$ and $\alpha,\tau>0$ with $L\alpha\le1/[8(e-1)]$.
For $0<\delta<1$, set $\ell=\log(4/\delta)$. Then, with probability at least $1-\delta$,
\begin{subequations}\label{eq:bmain}
\begin{equation}\label{eq:localization}
 \max_{0\le t\le T}\{f(x_t)-f_\star\}\le R,
 \qquad
 \frac1T\sum_{t<T}Q(\|\nabla f(x_t)\|)\le\frac{8R}{T\alpha},
\end{equation}
where the deterministic level $R$ is defined by
\begin{equation}\label{eq:radius}
 R:=C\left[
 \Delta+\frac{\alpha T\sigma_p^{2p}}{\tau^{2(p-1)}}
 +L\alpha^2T(2\tau)^{2-p}\sigma_p^p\ell
 +L\alpha^2\tau^2\ell^2\right]
\end{equation}
\end{subequations}
for a sufficiently large numerical constant $C>0$.
\end{theorem}

\noindent The proof is in Appendix~\ref{app:proof-descent}.

\begin{proof}[Proof of Theorem~\ref{th:known}]
\emph{Step 1. Bound the objective gap along the trajectory.}
First suppose $L\alpha\le1/[8(e-1)]$. By Theorem~\ref{th:B}, both
bounds in \eqref{eq:localization} hold on the same event of probability
at least $1-\delta$. We work on this event.
The stepsize and threshold in Theorem~\ref{th:known} satisfy
\[
 T\alpha\tau^{-2(p-1)}=1,\qquad
 T\alpha^2\tau^{2-p}=1,\qquad
 \alpha^2\tau^2=T^{-2(p-1)/(3p-2)}\le1 .
\]
Substituting into the definition of $R$ in \eqref{eq:radius} gives
\[
 R=C\left[\Delta+\sigma_p^{2p}
         +L\,2^{2-p}\sigma_p^p\ell+L T^{-2(p-1)/(3p-2)}\ell^2\right].
\]
Thus $R\le C(1+\ell^2)$ uniformly in $T$, with $C$ now depending only on $p,L,\Delta,\sigma_p$.

\smallskip\noindent\emph{Step 2. Recover the average squared gradient norm.}
By smoothness and the first inequality in \eqref{eq:localization},
\[
 \|\nabla f(x_t)\|^2\le2L(f(x_t)-f_\star)\le2LR
 \qquad\text{for every }t<T .
\]
When $s\le\tau$, we have $s^2=Q(s)$. When $s>\tau$, we have
$s^2=(s/\tau)Q(s)$. The preceding bound therefore controls the factor
needed to recover the squared norm above the threshold. Using the
second inequality in \eqref{eq:localization} gives
\begin{align*}
 \frac1T\sum_{t<T}\|\nabla f(x_t)\|^2
 &\le\max\left\{1,\frac{\sqrt{2LR}}{\tau}\right\}
          \frac1T\sum_{t<T}Q(\|\nabla f(x_t)\|)\\
 &\le\max\left\{1,\frac{\sqrt{2LR}}{\tau}\right\}
          \frac{8R}{T\alpha}.
\end{align*}
Since $\tau\ge1$, Step~1 bounds the maximum by $C(1+\ell)$.
Together with $1/(T\alpha)=T^{-2(p-1)/(3p-2)}$, this yields
\[
 \frac1T\sum_{t<T}\|\nabla f(x_t)\|^2
 \le C(1+\ell)(1+\ell^2)T^{-2(p-1)/(3p-2)} .
\]
This proves \eqref{eq:known-square} because
$(1+\ell)(1+\ell^2)\le2(1+\ell^3)$.

\smallskip\noindent\emph{Step 3. Cover small budgets.}
Since $p\le2$, we have $\alpha\le T^{-1/2}$.
If the stepsize condition fails, then $T<[8(e-1)L]^2$.
Each update has length at most $\alpha\tau\le1$, so
\[
 \|\nabla f(x_t)\|\le \|\nabla f(x_0)\|+L\|x_t-x_0\|
 \le \sqrt{2L\Delta}+LT .
\]
Since $2(p-1)/(3p-2)\le1/2$, it follows that
\[
 T^{2(p-1)/(3p-2)}\frac1T\sum_{t<T}\|\nabla f(x_t)\|^2
 \le \sqrt{T}\,\bigl(\sqrt{2L\Delta}+LT\bigr)^2 .
\]
For $T<[8(e-1)L]^2$, the right-hand side is bounded by a constant
depending only on $L$ and $\Delta$. Thus \eqref{eq:known-square} also
holds when the stepsize condition fails.
\end{proof}

\subsection{Verifying an iterate after one run}
\label{sec:verification}
For known $p$, we sample iterates uniformly from one run of clipped SGD.
We then use fresh gradients to select a point with a small gradient norm.

\begin{lemma}[Verification with fresh gradient samples]\label{lem:validation}
Condition on the history used to choose a set $\mathcal H$ of $H$ labeled
candidates. Repeated draws of the same point have distinct labels and are
scored separately. For each $x\in\mathcal H$, query $D$ fresh blocks of
$m$ gradients at $x$ and compute
\begin{equation}\label{eq:validation-score}
 V(x)=\operatorname{median}_{1\le j\le D}
       \left\|\frac1m\sum_{i=1}^m g_{x,j,i}\right\|.
\end{equation}
Choose $\widehat x\in\arg\min_{x\in\mathcal H}V(x)$.
For $0<\eta<1$ and $D\ge8\log(H/\eta)$, both inequalities below hold
with conditional probability at least $1-\eta$.
\begin{align*}
 \max_{x\in\mathcal H}\big|V(x)-\|\nabla f(x)\|\big|
 &\le 8c_p\sigma_p m^{-(p-1)/p},\\
 \|\nabla f(\widehat x)\|
 &\le\min_{x\in\mathcal H}\|\nabla f(x)\|+16c_p\sigma_p m^{-(p-1)/p}.
\end{align*}
Here $c_p$ is the constant in Lemma~\ref{lem:block}.
\end{lemma}
\begin{proof}
\emph{Accuracy of one block.}
Fix $x\in\mathcal H$ and let $\mathcal F_{j-1}$ be the history just before
block $j$ at $x$. By the reverse triangle inequality,
\[
 \left|\left\|\frac1m\sum_{i=1}^m g_{x,j,i}\right\|-\|\nabla f(x)\|\right|
 \le \left\|\frac1m\sum_{i=1}^m\bigl(g_{x,j,i}-\nabla f(x)\bigr)\right\|.
\]
The samples in the block satisfy \eqref{ass} at the same point $x$.
Applying Lemma~\ref{lem:block} to the centered samples gives
\[
 \mathbb E\!\left[
   \left\|\frac1m\sum_{i=1}^m\bigl(g_{x,j,i}-\nabla f(x)\bigr)\right\|
   \,\middle|\,\mathcal F_{j-1}\right]
 \le c_p\sigma_p m^{-(p-1)/p}.
\]
Set $\varepsilon=8c_p\sigma_p m^{-(p-1)/p}$. If $\sigma_p=0$, every
block mean equals $\nabla f(x)$ almost surely, so $V(x)=\|\nabla f(x)\|$
for every candidate and both conclusions follow.
For $\sigma_p>0$, conditional Markov's inequality gives
\[
 \Pr\!\left(
 \left|\left\|\frac1m\sum_{i=1}^m g_{x,j,i}\right\|-\|\nabla f(x)\|\right|
 >\varepsilon\,\middle|\,\mathcal F_{j-1}\right)
 \le \frac{c_p\sigma_p m^{-(p-1)/p}}{\varepsilon}=\frac18 .
\]

\smallskip\noindent\emph{Accuracy of the median.}
Let $I_j$ indicate that the error of block $j$ exceeds $\varepsilon$.
Since $2^{I_j}=1+I_j$, we have
$\mathbb E[2^{I_j}\mid\mathcal F_{j-1}]\le9/8$.
When conditioning on $\mathcal F_{D-1}$, the first $D-1$ factors are
known. Iterating this argument gives
\[
 \mathbb E\!\left[\prod_{j=1}^D2^{I_j}\right]
 \le\frac98\,\mathbb E\!\left[\prod_{j=1}^{D-1}2^{I_j}\right]
 \le(9/8)^D .
\]
These expectations remain conditional on the history used to choose $\mathcal H$.
If $\sum_{j=1}^D I_j<D/2$, a strict majority of scores lie within
$\varepsilon$ of $\|\nabla f(x)\|$, so the median does too. Hence
\begin{align*}
 \Pr\!\left(\big|V(x)-\|\nabla f(x)\|\big|>\varepsilon\right)
 \le\Pr\!\left(\sum_{j=1}^D I_j\ge D/2\right) \le 2^{-D/2}\,\mathbb E\!\left[\prod_{j=1}^D 2^{I_j}\right]
 \le\left(\frac{9}{8\sqrt2}\right)^D\le e^{-D/8}.
\end{align*}
A union bound over $\mathcal H$ gives failure probability at most
$He^{-D/8}\le\eta$.

\smallskip\noindent\emph{Selection error.}
On this simultaneous event, take $x_*\in\arg\min_{x\in\mathcal H}\|\nabla f(x)\|$.
The score errors at $\widehat x$ and $x_*$ are both at most $\varepsilon$, so
\[
 \|\nabla f(\widehat x)\|\le V(\widehat x)+\varepsilon
 \le V(x_*)+\varepsilon\le\|\nabla f(x_*)\|+2\varepsilon .
\]
This proves the second bound for every minimizer of $V$.
\end{proof}

\paragraph{Verification procedure.}
Run clipped SGD for $T$ steps as in Theorem~\ref{th:known}. Set
\begin{equation}\label{eq:known-verification-size}
 H=\left\lceil\log_4(3/\delta)\right\rceil,\qquad
 D=\left\lceil8\log(3H/\delta)\right\rceil,\qquad
 m=\left\lceil T^{p/(3p-2)}\right\rceil .
\end{equation}
Draw $H$ indices independently and uniformly with replacement from
$\{0,\ldots,T-1\}$. Let $\mathcal H$ contain the corresponding iterates. Compute $V(x)$ from \eqref{eq:validation-score} for each
$x\in\mathcal H$ and return
\[
 \widehat x\in\arg\min_{x\in\mathcal H}V(x).
\]

\begin{corollary}[Clipped SGD with verification]\label{cor:known-verify}
With the choices in \eqref{eq:known-verification-size}, the procedure uses
$T+HDm$ gradient queries. With probability at least $1-\delta$,
\[
 \|\nabla f(\widehat x)\|
 \le C\bigl(1+\log^{3/2}(12/\delta)\bigr)T^{-(p-1)/(3p-2)} .
\]
Here $C$ depends only on $p,L,\Delta,\sigma_p$. The
additional verification queries cost $O(T^{p/(3p-2)})$, which is
sublinear in $T$ for every $p>1$.
\end{corollary}

\begin{proof}
\emph{Step 1. Count the iterates with small gradients.}
Apply \eqref{eq:known-square} with failure probability $\delta/3$.
With probability at least $1-\delta/3$,
\[
 \frac1T\sum_{t=0}^{T-1}\|\nabla f(x_t)\|^2
 \le C\bigl(1+\log^3(12/\delta)\bigr)T^{-2(p-1)/(3p-2)}
 =: A_T^2 .
\]
Here $A_T$ is the positive square root of the bound and is used only
in the proof. Fix a trajectory satisfying this inequality. Each index
with $\|\nabla f(x_t)\|>2A_T$ contributes more than $4A_T^2$ to the
sum of squared norms. Consequently,
\[
 \frac{\big|\{0\le t<T:\|\nabla f(x_t)\|>2A_T\}\big|}{T}
 \le \frac{1}{4TA_T^2}\sum_{t=0}^{T-1}\|\nabla f(x_t)\|^2
 \le \frac14 .
\]
Thus at least three quarters of the training indices have gradient norm
at most $2A_T$.

\smallskip\noindent\emph{Step 2. Sample a candidate with a small gradient.}
Conditional on this trajectory, each uniform draw misses all such indices
with probability at most $1/4$. The draws are independent, so
\[
 \Pr\!\left(\min_{x\in\mathcal H}\|\nabla f(x)\|>2A_T
          \,\middle|\,x_0,\ldots,x_{T-1}\right)
 \le (1/4)^H\le\delta/3 .
\]
The last inequality follows from $H\ge\log_4(3/\delta)$.
This is where the squared gradient bound in \eqref{eq:known-square}
reduces the number of candidates needed for verification.

\smallskip\noindent\emph{Step 3. Select a point using fresh samples.}
Given the training history and the sampled candidates, the choice of
$D$ satisfies $D\ge8\log(H/\eta)$ with $\eta=\delta/3$.
Lemma~\ref{lem:validation} therefore gives, with conditional probability
at least $1-\delta/3$,
\[
 \|\nabla f(\widehat x)\|
 \le\min_{x\in\mathcal H}\|\nabla f(x)\|
       +16c_p\sigma_p m^{-(p-1)/p}.
\]
The probability of training failure is at most $\delta/3$.
By Step~2, the probability that training succeeds but all $H$ draws
miss the indices with gradient norm at most $2A_T$ is at most $\delta/3$.
The conditional verification bound holds for every candidate set, so
averaging over the history gives a failure probability of at most $\delta/3$
for verification as well. By a union bound, with probability at least
$1-\delta$,
\[
 \|\nabla f(\widehat x)\|\le 2A_T+16c_p\sigma_p m^{-(p-1)/p}.
\]

\smallskip\noindent\emph{Step 4. Match the verification accuracy to the training rate.}
To make the verification error decay at least as fast as the training
bound, it suffices to choose
\[
 m^{-(p-1)/p}\le T^{-(p-1)/(3p-2)}
 \quad\Longleftrightarrow\quad m\ge T^{p/(3p-2)} .
\]
Equation~\eqref{eq:known-verification-size} takes the smallest such integer.
Using $\sqrt{1+\log^3(12/\delta)}\le1+\log^{3/2}(12/\delta)$ in $A_T$
and absorbing the problem-dependent factors into $C$ gives the stated bound.

Training uses one query at each of the $T$ updates. Each of the $H$
candidates uses $D$ blocks of $m$ fresh samples, giving $T+HDm$ queries
in total. At fixed confidence, $H$ and $D$ are independent of $T$ and
$p/(3p-2)<1$. Thus the total is $T+o(T)$.
\end{proof}

\section{Clipped SGD with a sliding window of batch means}
\label{sec:streaming-mom}

Section~\ref{sec:verification} uses fresh gradients after training to select
an iterate. Here we score candidates during training, so selecting an
output requires no additional gradient queries.
At each update, we compute the mean of a fresh batch of stochastic gradients
and discard the individual samples. We keep the $D$ most recent batch means
in a sliding window. Once we have collected $D$ means, we select one of
them at each update and use its norm to score the current iterate.

\subsection{Sliding-window clipped SGD}

\paragraph{Majority-ball selector.}
Given vectors $y_1,\ldots,y_D$, form a closed ball around each $y_j$ and
determine the smallest radius for which that ball contains strictly more
than half of the vectors, including its center.
Let $M(y_1,\ldots,y_D)$ be any center that attains the minimum of
these radii \citep[Algorithm~2]{hsu}. We will use the selected vector to
determine the update direction.

\begin{selectorlemma}[Majority-ball property, {\citealp[Proposition~8]{hsu}}]\label{lem:majority}
Let $u\in\mathbb R^d$ and $r\ge0$. If $\|y_i-u\|\le r$ for strictly
more than $D/2$ indices $i$, then
\[
 \|M(y_1,\ldots,y_D)-u\|\le 3r .
\]
\end{selectorlemma}
\paragraph{Updating the iterate.}
Let $T$ be the total number of individual gradient queries available.
Choose a batch size $m$ and an odd window length $D$ so that the number
of updates $K=\lfloor T/m\rfloor$ satisfies $K\ge2D$.
At each $t=0,\ldots,K-1$, keep $x_t$ fixed while collecting $m$ fresh
gradients $g_{t,1},\ldots,g_{t,m}$, and compute
\[
 y_t=\frac1m\sum_{i=1}^m g_{t,i}.
\]
Append $y_t$ to the window and discard its oldest mean if the window now
holds more than $D$ means. Use the current batch mean during initialization.
The direction estimate at each stage is
\[
 h_t=
 \begin{cases}
 y_t,& 0\le t<D-1,\\
 M(y_{t-D+1},\ldots,y_t),& D-1\le t<K .
 \end{cases}
\]
Take stepsize $1/D$ and clipping threshold $\tau=\sqrt{D/K}$. The full update is
\begin{equation}
 x_{t+1}=x_t-\frac1D\cP_\tau(h_t)
        =x_t-\frac{h_t}{D\max\{1,\|h_t\|/\tau\}} .
 \label{eq:stream-update}
\end{equation}
The algorithm uses exactly $Km\le T$ individual gradient samples.

\paragraph{Selecting an output.}
For each $x_t$ with $D-1\le t\le K-1$, assign the score $\|h_t\|$
before projection. There are $N=K-D+1$ such iterates. Both rules
return $\widehat x=x_R$.
For deterministic selection, choose
\[
 R\in\underset{D-1\le t<K}{\operatorname{argmin}}\,\|h_t\|.
\]
For randomized selection, choose any $\lceil N/2\rceil$ indices with
the lowest scores. Draw $R$ uniformly from these indices.
Neither rule requires additional gradient queries.

\subsection{High-probability guarantee}

\begin{theorem}[Clipping a sliding window of batch means]\label{th:stream}
Let $K=\lfloor T/m\rfloor$ and suppose $K\ge2D$. For the chosen output
rule, let the odd window length $D$ satisfy
\[
 D\ge
 \begin{cases}
  8\max\{2,\log(2/\delta)\}, & \text{for randomized output},\\
  8\max\{2,\log(2T/\delta)\}, & \text{for deterministic output}.
 \end{cases}
\]
For an explicit schedule, take the smallest such $D$.
With probability at least $1-\delta$,
\begin{equation}
 \max\!\left\{\|\nabla f(\widehat x)\|,\,
       \frac1K\sum_{t=0}^{K-1}\|\nabla f(x_t)\|\right\}
 \le C_p\left[(1+\Delta+L)\sqrt{D/K}
             +\sigma_p m^{-(p-1)/p}\right].
 \label{eq:stream-master}
\end{equation}
For known $p$ and $T\ge4D$, use this window length and take
$m=\max\{1,\lfloor\tfrac12(T/D)^{p/(3p-2)}\rfloor\}$.
Then $K\ge2D$ and, with probability at least $1-\delta$,
\[
 \max\!\left\{\|\nabla f(\widehat x)\|,\,
       \frac1K\sum_{t=0}^{K-1}\|\nabla f(x_t)\|\right\}
 \le C_p(1+\Delta+L+\sigma_p)(D/T)^{(p-1)/(3p-2)} .
\]
The constants $C_p$ depend only on $p$.
\end{theorem}

\begin{corollary}[A batch size independent of the tail index]\label{cor:stream-unknown}
Choose $D$ first as in the explicit schedule of Theorem~\ref{th:stream}.
If $T\ge4D$, take $m=\max\{1,\lfloor\sqrt{T/D}/2\rfloor\}$.
With probability at least $1-\delta$,
\[
 \max\!\left\{\|\nabla f(\widehat x)\|,\,
        \frac1K\sum_{t=0}^{K-1}\|\nabla f(x_t)\|\right\}
 \le C_p\left[(1+\Delta+L)(D/T)^{1/4}
           +\sigma_p(D/T)^{(p-1)/(2p)}\right].
\]
\end{corollary}

\begin{remark} \label{rem:sliding-cost}
A single-sample clipped update uses one oracle call, $O(d)$ working memory,
and $O(d)$ arithmetic beyond the oracle. Here each update uses $m$ new
oracle calls. Its batch mean can be accumulated in $O(md)$ arithmetic
with one $d$-dimensional accumulator. A circular buffer holds at most $D$
completed means, giving $O(Dd)$ estimator memory.
For each candidate center, we store its $D$ distances in a temporary
array and can find the median by linear-time selection. Reusing this array
for each center requires only $O(D)$ additional storage. Once the
window contains $D$ means, an update costs $O(md+D^2d)$ arithmetic
operations beyond the oracle calls. With the choice in Theorem~\ref{th:stream}, the window length $D$ is only
logarithmic.

Alternatively, store the $D\times D$ matrix of pairwise distances between
batch means. Build the matrix as the window fills. Each subsequent update
replaces one mean, so only its row and column change. Computing the new
distances costs $O(Dd)$ arithmetic. To keep the matrix intact, copy one row
at a time into a temporary array of length $D$ before selecting its median.
This costs $O(D^2)$ arithmetic across all rows. With this cache, a full update
costs $O(md+Dd+D^2)$ arithmetic beyond the oracle and the estimator uses
$O(Dd+D^2)$ memory.

\end{remark}

\begin{proof}[Proof of Theorem~\ref{th:stream}]
\emph{Step 1. Bound the change in the true gradient across a window.}
Fix $t$ with $D-1\le t<K$. The window contains batch means
computed at $x_{t-D+1},\ldots,x_t$. By \eqref{eq:stream-update}, each
step has length at most $\rho=\tau/D=1/\sqrt{KD}$. For every
$t-D+1\le s\le t$,
\[
 \|x_s-x_t\|
 \le \sum_{i=s}^{t-1}\|x_{i+1}-x_i\|
 \le (t-s)\rho\le D\rho=\tau .
\]
Smoothness therefore gives
\[
 \|\nabla f(x_s)-\nabla f(x_t)\|\le L\tau .
\]
This bound holds on every trajectory, including during initialization.

\smallskip\noindent
\emph{Step 2. Bound the estimation error.}
We first control each batch mean at its own query point. We then use
Step~1 to compare the means with the same gradient $\nabla f(x_t)$.
Set $h=D/8$. The choice of $D$ in Theorem~\ref{th:stream} gives $h\ge2$
and
\[
 h\ge
 \begin{cases}
 \log(2/\delta), & \text{for randomized output},\\
 \log(2T/\delta), & \text{for deterministic output}.
 \end{cases}
\]
Here $h$ is the moment order used in the proof, whereas $h_t$ is the
vector returned by the selector.

For a batch in the window, the average noise is
\[
 y_s-\nabla f(x_s)=\frac1m\sum_{i=1}^m
                  \bigl(g_{s,i}-\nabla f(x_s)\bigr).
\]
Let $\mathcal F_s$ be the history just before sampling this batch.
By conditional unbiasedness and Lemma~\ref{lem:block},
\[
 \mathbb E[y_s\mid\mathcal F_s]=\nabla f(x_s),\qquad
 \left(\mathbb E\big[\|y_s-\nabla f(x_s)\|^p\mid\mathcal F_s\big]\right)^{1/p}
 \le c_p\sigma_p m^{-(p-1)/p} .
\]
Consider the scalar median of the $D$ noise norms,
\[
 Z=\underset{t-D+1\le s\le t}{\operatorname{median}}\,
             \|y_s-\nabla f(x_s)\| .
\]

Set $a=c_p\sigma_p m^{-(p-1)/p}$. If $\sigma_p=0$, each batch mean
equals its own gradient $\nabla f(x_s)$ almost surely, so $Z=0$.
For $\sigma_p>0$, fix $u\ge1$ and call a block bad if its noise norm
exceeds $au$. Conditional Markov's inequality gives
\[
 \Pr\bigl(\|y_s-\nabla f(x_s)\|>au\mid\mathcal F_s\bigr)
 \le \frac{\mathbb E\big[\|y_s-\nabla f(x_s)\|^p\mid\mathcal F_s\big]}
          {a^p u^p}
 \le u^{-p}.
\]
Since $D$ is odd, $Z$ is the $j$th smallest noise norm for $j=(D+1)/2$.
Thus $Z>au$ requires at least $D-j+1=j$ bad blocks.

Fix any $j$ indices $s_1<\cdots<s_j$ in the window before observing
the batches. Just before sampling block $s_j$, the outcomes of the
preceding $j-1$ selected blocks are known. The tower property gives
\begin{align*}
 &\Pr(\text{all }j\text{ selected blocks are bad})\\
 &\quad=\mathbb E\!\left[
    \mathbf 1_{\{\text{first }j-1\text{ selected blocks are bad}\}}
    \Pr(\text{block }s_j\text{ is bad}\mid\mathcal F_{s_j})\right]\\
 &\quad\le u^{-p}\Pr(\text{first }j-1\text{ selected blocks are bad}).
\end{align*}
Repeating this argument at $s_{j-1},\ldots,s_1$ gives an upper bound
of $(u^{-p})^j$ for the joint probability. At each step we condition
only on the history before the corresponding block.

Taking a union bound over the $\binom Dj$ possible subsets and using
$\binom Dj\le\sum_{i=0}^D\binom Di=2^D$ yields
\[
 \Pr(Z>au)\le\min\{1,\tbinom Dj u^{-pj}\}
             \le\min\{1,2^D u^{-pj}\}.
\]
Since $pj\ge D/2=4h$, taking $u=8z$ for $z\ge1$ gives
\[
 \Pr(Z>8az)\le 2^D8^{-pj}z^{-pj}
             \le 2^{-D/2}z^{-pj}\le z^{-pj}.
\]
Integrate this tail bound above $1$ and bound the probability by $1$
below that point to obtain
\begin{align*}
 \mathbb E\left[\left(\frac{Z}{8a}\right)^h\right]
 &=h\int_0^\infty z^{h-1}\Pr(Z>8az)\,dz\\
 &\le h\int_0^1 z^{h-1}\,dz+h\int_1^\infty z^{h-1-pj}\,dz\\
 &=1+\frac{h}{pj-h}\le2 .
\end{align*}
Thus $(\mathbb E Z^h)^{1/h}\le 8\,2^{1/h}a$, which also holds in the
noiseless case.

By the definition of the median, at least $j$ indices satisfy
$\|y_s-\nabla f(x_s)\|\le Z$. For each of these indices, Step~1 and the
triangle inequality give
\begin{align*}
 \|y_s-\nabla f(x_t)\|
 &\le \|y_s-\nabla f(x_s)\|+\|\nabla f(x_s)-\nabla f(x_t)\|\\
 &\le Z+L\tau .
\end{align*}
Hence a strict majority of the batch means lie in the ball of radius
$Z+L\tau$ around $\nabla f(x_t)$. Applying Lemma~\ref{lem:majority}
to these $D$ means with $u=\nabla f(x_t)$ and $r=Z+L\tau$ gives
\[
 e_t:=\|h_t-\nabla f(x_t)\|
 =\|M(y_{t-D+1},\ldots,y_t)-\nabla f(x_t)\|
 \le 3(Z+L\tau).
\]
Minkowski's inequality and the moment bound for $Z$ now imply
\[
 (\mathbb E e_t^h)^{1/h}
 \le 3L\tau+3(\mathbb E Z^h)^{1/h}
 \le 3L\tau+24\,2^{1/h}c_p\sigma_p m^{-(p-1)/p} .
\]
Using $2^{1/h}\le\sqrt2$ yields
\begin{equation}
 (\mathbb E e_t^h)^{1/h}
 \le C_p\big(L\tau+\sigma_p m^{-(p-1)/p}\big).
 \label{eq:stream-error}
\end{equation}
This bound holds for each fixed $t$ with $D-1\le t<K$. Adjacent windows share
$D-1$ batch means. Step~4 combines the bounds for different $t$ without
assuming independence between windows.

\smallskip\noindent
\emph{Step 3. Convert estimation accuracy into descent.}
We first show that for all vectors $u,v$ and $\tau>0$,
\begin{equation}
 \left\langle u,\frac{v}{\max\{\tau,\|v\|\}}\right\rangle
 \ge \|u\|-2\|v-u\|-\tau/4 .
 \label{eq:direction}
\end{equation}
The vector in the second argument has norm at most one. Writing
$u=v+(u-v)$ and applying \mbox{Cauchy-Schwarz} gives
\[
 \left\langle u,\frac{v}{\max\{\tau,\|v\|\}}\right\rangle
 \ge \frac{\|v\|^2}{\max\{\tau,\|v\|\}}-\|u-v\| .
\]
For $s=\|v\|\ge\tau$, the fraction equals $s$. For $0\le s\le\tau$,
\[
 \frac{s^2}{\tau}
 =s-\frac{\tau}{4}+\frac{(s-\tau/2)^2}{\tau}\ge s-\frac{\tau}{4}.
\]
Using $s\ge\|u\|-\|u-v\|$ proves \eqref{eq:direction}.

Since $\rho=\tau/D$, the step in \eqref{eq:stream-update} is
$-\rho h_t/\max\{\tau,\|h_t\|\}$. Smoothness and \eqref{eq:direction}
with $u=\nabla f(x_t)$ and $v=h_t$ imply
\begin{align*}
 f(x_{t+1})-f(x_t)
 &\le -\rho\left\langle\nabla f(x_t),
                  \frac{h_t}{\max\{\tau,\|h_t\|\}}\right\rangle
             +\frac{L\rho^2}{2}\\
 &\le -\rho\|\nabla f(x_t)\|+2\rho e_t+\frac{\rho\tau}{4}
             +\frac{L\rho^2}{2}.
\end{align*}
An overline denotes the average over $t=D-1,\ldots,K-1$.
Summing over these indices, using $f(x_K)\ge f_\star$ and dividing
by $N\rho$ gives
\[
 \overline{\|\nabla f(x_t)\|}
 \le \frac{f(x_{D-1})-f_\star}{N\rho}
       +2\overline{e_t}+\frac{\tau}{4}+\frac{L\rho}{2}.
\]

To bound the initial term, smoothness at $x_0$ gives
\[
 f_\star\le f\bigl(x_0-\nabla f(x_0)/L\bigr)
 \le f(x_0)-\frac{\|\nabla f(x_0)\|^2}{2L}.
\]
Thus $\|\nabla f(x_0)\|\le\sqrt{2L\Delta}\le L+\Delta$.
The first $D-1$ steps cover a total distance at most $\tau$, so
\begin{align*}
 f(x_{D-1})-f_\star
 &\le \Delta+\tau\|\nabla f(x_0)\|+L\tau^2/2
 \le 2\Delta+3L/2,\\
 \|\nabla f(x_t)\|&\le \|\nabla f(x_0)\|+L\tau
 \le \Delta+2L \qquad (t<D-1).
\end{align*}
Here $K\ge2D$ gives $\rho\le\tau\le1$ and $N\ge K/2$. In particular,
$1/(N\rho)\le2/(K\rho)=2\tau$. Substitution gives
\[
 \overline{\|\nabla f(x_t)\|}
 \le C(1+\Delta+L)\tau+2\overline{e_t}.
\]
We include the first $D-1$ gradients using $D/K=\tau^2$ and the bound
$\Delta+2L$ on their norms. This gives
\begin{align*}
 \frac1K\sum_{t=0}^{K-1}\|\nabla f(x_t)\|
 &=\frac1K\sum_{t=0}^{D-2}\|\nabla f(x_t)\|
    +\frac NK\,\overline{\|\nabla f(x_t)\|}\\
 &\le(\Delta+2L)\tau^2+\overline{\|\nabla f(x_t)\|}\\
 &\le C(1+\Delta+L)\tau+2\overline{e_t},
\end{align*}
after increasing the numerical constant $C$.

\smallskip\noindent
\emph{Step 4. Certify the returned iterate.}
Let $E$ denote the right-hand side of \eqref{eq:stream-error}.
For either output rule, the triangle inequality gives
\[
 \|\nabla f(x_R)\|\le\|h_R\|+e_R,\qquad
 \overline{\|h_t\|}\le\overline{\|\nabla f(x_t)\|}+\overline{e_t}.
\]
The selected index $R$ depends on the observed estimates. We show how
each rule controls the error at this index and the average error.

\smallskip\noindent
\emph{Deterministic output.}
The minimum score is at most the average score. Hence
\[
 \|\nabla f(x_R)\|
 \le\overline{\|\nabla f(x_t)\|}+\overline{e_t}+e_R .
\]
A bound on the largest error controls both error terms, regardless of
which index minimizes the score. By \eqref{eq:stream-error}
and Markov's inequality,
\[
 \Pr(e_t>\exp(1)E)\le\frac{\mathbb E e_t^h}{\exp(h)E^h}\le\exp(-h).
\]
Taking a union bound over $N\le K\le T$ indices and using
$h\ge\log(2T/\delta)$ gives
\[
 \Pr\!\left(\max_{D-1\le t<K}e_t>\exp(1)E\right)
 \le N\exp(-h)\le T\exp(-h)\le\delta/2 .
\]

\smallskip\noindent
\emph{Randomized output.}
The selected score is among the lowest $\lceil N/2\rceil$ scores.
At least $N-\lceil N/2\rceil+1\ge N/2$ scores are therefore at least
$\|h_R\|$. Summing those scores gives
\[
 \frac N2\|h_R\|\le\sum_{t=D-1}^{K-1}\|h_t\|,\qquad
 \|\nabla f(x_R)\|
 \le 2\overline{\|\nabla f(x_t)\|}+2\overline{e_t}+e_R .
\]
Condition on the entire training history before drawing $R$. The errors
are then fixed, and each index has selection probability at most
$1/\lceil N/2\rceil\le2/N$. Consequently,
\begin{align*}
 \mathbb E[e_R^h\mid\text{training history}]
 &=\sum_{t=D-1}^{K-1} e_t^h\Pr(R=t\mid\text{training history})\\
 &\le \frac2N\sum_{t=D-1}^{K-1}e_t^h .
\end{align*}
Taking expectations and using \eqref{eq:stream-error} term by term
gives $\mathbb E e_R^h\le 2E^h$. For the average error, Minkowski's
inequality gives
\[
 \left(\mathbb E\big[(\overline{e_t})^h\big]\right)^{1/h}
 \le\frac1N\sum_{t=D-1}^{K-1}(\mathbb E e_t^h)^{1/h}\le E .
\]
Applying Markov's inequality to both errors and taking a union bound gives
\[
 \Pr\!\left(\max\{e_R,\overline{e_t}\}>\exp(1)2^{1/h}E\right)
 \le \frac{2E^h+E^h}{2\exp(h)E^h}\le2\exp(-h)\le\delta .
\]
Here it suffices to take $h\ge\log(2/\delta)$ because the probability
bound involves only the selected error and the average error.

For either rule, with probability at least $1-\delta$, both errors
are bounded by a numerical constant times $E$. On that same event,
Step~3 bounds the full average and the score comparison bounds the
returned gradient. Substituting $\tau=\sqrt{D/K}$ and the expression
for $E$ proves \eqref{eq:stream-master}.

\smallskip\noindent
\emph{Step 5. Choose the batch size.}
Let $u=T/D\ge4$. Since $K=\lfloor T/m\rfloor$, the two powers to
balance in \eqref{eq:stream-master} are $\sqrt{m/u}$ and $m^{-(p-1)/p}$.
Equating them before rounding gives
\[
 m^{1/2+(p-1)/p}=u^{1/2},\qquad
 m=u^\gamma,\qquad \gamma=\frac{p}{3p-2}\in[1/2,1).
\]
Halving $u^\gamma$ before rounding ensures that $K\ge2D$, so at least
half the updates use a full window. Indeed, $u^\gamma/2\ge1$ since $u\ge4$
and $\gamma\ge1/2$. Using $\lfloor z\rfloor\ge z/2$ for $z\ge1$, we obtain
\[
 \frac{u^\gamma}{4}\le m\le\frac{u^\gamma}{2}\le\frac u2 .
\]
Thus $T/m\ge 2D$ and $K\ge2D$ because $2D$ is an integer. Also
$K\ge T/(2m)$, so
\begin{align*}
 \sqrt{D/K}&\le\sqrt{2m/u}\le u^{-(1-\gamma)/2},\\
 m^{-(p-1)/p}&\le4^{(p-1)/p}u^{-\gamma(p-1)/p}.
\end{align*}
Since $(1-\gamma)/2=\gamma(p-1)/p=(p-1)/(3p-2)$, substituting both
bounds into \eqref{eq:stream-master} proves the claimed rate.
\end{proof}

\begin{proof}[Proof of Corollary~\ref{cor:stream-unknown}]
	Let $u=T/D\ge4$. Since $z/2\le\lfloor z\rfloor\le z$
	for every $z\ge1$, we have
	$
	\frac{\sqrt{u}}{4}\le m\le\frac{\sqrt{u}}{2}$.
	Since $m\le u/2$, we have $T/m\ge2D$ and hence
	$K=\lfloor T/m\rfloor\ge2D$.
	Moreover, $K\ge T/(2m)$, which gives
	$
	\sqrt{\frac{D}{K}}
	\le \sqrt{\frac{2m}{u}}
	\le u^{-1/4}$.
	The lower bound on $m$ yields
	\[
	m^{-(p-1)/p}
	\le 4^{(p-1)/p}u^{-(p-1)/(2p)}.
	\]
	Substituting these bounds into
	\eqref{eq:stream-master} completes the proof.
\end{proof}

\section{Adapting to an unknown tail index on one trajectory}
\label{sec:adaptive-trajectory}

Theorem~\ref{th:stream} uses $p$ to choose the batch size that attains the
optimal gradient-norm rate. In this section,  we recover that rate up to logarithmic
factors for a single output point without knowing $p$.
Larger batches improve the accuracy of a gradient estimate. Smaller batches
allow more updates within the same query budget. The method below starts with
a large batch and decreases its size over time. The algorithm runs $K$
updates and checks a point with a fresh large batch when its preliminary
gradient norm has decreased sufficiently.

\subsection{Clipped SGD with decreasing batch sizes}

Given the query budget $T$ and failure probability $\delta$, let $n$ be the
largest power of two such that
\[
 n\bigl(1+2\lceil\log_2 T\rceil\bigr)\le T .
\]
The quantity \(n\) will determine the sample budget for gradient estimation at each iteration and for each subsequent check. Let $D$ be the smallest odd integer satisfying $D\ge32\log(2T/\delta)$.
We take $D$ odd only to simplify the proof.
Set
\[
 K=\left\lfloor\sqrt{n/D}\right\rfloor,\qquad
 b_t=\left\lfloor\frac{n}{Dt}\right\rfloor
 \quad(1\le t\le K).
\]
We consider budgets for which $n\ge D$, so all these block sizes are positive. To estimate $\nabla f(x)$, draw $D$ blocks of $b$ fresh stochastic gradients
at $x$. Average the gradients within each block and apply the majority-ball
selector $M$ from Section~\ref{sec:streaming-mom} to the $D$ block means.

At iteration $t=1,\ldots,K$, take the following steps at $x_{t-1}$.
\begin{enumerate}
\item Compute a preliminary estimate $\widetilde h_t$ with block size $b_t$.
      Set $h_t=\widetilde h_t$.
\item At $t=1$, record $x_0$ with score $\|\widetilde h_1\|$ and initialize the
      reference score $r=\|\widetilde h_1\|$.
      At $t>1$, perform a check when
      \[
        \|\widetilde h_t\|\le r/2,\qquad r>\|\widetilde h_1\|/n .
      \]
      On a check, compute a fresh estimate $h_t$ at the same point with the
      original block size $b_1$. Record $x_{t-1}$ with score $\|h_t\|$.
      Reset $r$ to $\|\widetilde h_t\|$, the preliminary norm that triggered
      this check.
\item Take the clipped step
      \begin{equation}
      x_t=x_{t-1}-\cP_{1/\sqrt{t}}(h_t)
      =x_{t-1}-\frac{h_t}{\max\{1,\sqrt{t}\,\|h_t\|\}} .
      \label{eq:adaptive-update}
      \end{equation}
\end{enumerate}
We record only the initial point $x_0$ and the iterates at which a check
occurs. Return the recorded point with the smallest score,
\[
 \widehat x=x_{t-1},\qquad
 t\in\underset{j\ \text{recorded}}{\operatorname{argmin}}\,\|h_j\|.
\]
The preliminary norms decide when to make a check.
Every score entered in the final comparison uses the same block size $b_1$,
including the initial score. A check also supplies the direction for that
iteration's update.

\subsection{High-probability guarantee}

\begin{theorem}[Single-trajectory adaptation]\label{thm:adaptive-trajectory}
For any budget for which $n$ exists and $n\ge D$, the algorithm uses at most
$T$ oracle calls on every realization. For $1<p\le2$, with probability
at least $1-\delta$, the output satisfies
\[
 \|\nabla f(\widehat x)\|
 \le C_p\bigl[\Delta+(1+L)\log(en)+\sigma_p\bigr]
             \left(\frac{D}{n}\right)^{\frac{p-1}{3p-2}} .
\]
The constant $C_p$ depends only on $p$. Since $n=\Theta(T/\log(eT))$
and $D=\Theta(\log(2T/\delta))$, the gradient-norm bound at fixed
confidence is $\widetilde O(T^{-(p-1)/(3p-2)})$. The total oracle
complexity for $\|\nabla f(\widehat x)\|\le\epsilon$ is therefore
$\widetilde O(\epsilon^{-(3p-2)/(p-1)})$.
\end{theorem}

\begin{remark}
Each preliminary estimate uses $Db_t$ queries and each check uses
another $Db_1$. With $q$ checks, the total is
$N_{\mathrm{call}}=\sum_{t=1}^K Db_t+qDb_1$.
Using the temporary array in Remark~\ref{rem:sliding-cost}, the $K+q$
estimates require $O(dN_{\mathrm{call}}+dD^2(K+q))$ arithmetic operations
beyond the oracle calls and $O(Dd)$ working memory. 
\end{remark}

\begin{proof}[Proof of Theorem~\ref{thm:adaptive-trajectory}]
\emph{Step 1. Count all oracle calls.}
Let $q$ denote the number of checks after initialization.
The initial score uses the first preliminary estimate, so recording
$x_0$ costs no additional calls. Each subsequent check replaces $r$ by
the preliminary norm that triggered it. This norm is at most half the
previous value of $r$. Thus, after $q$ checks,
\[
 r\le 2^{-q}\|\widetilde h_1\|.
\]
Since $n$ is a power of two, $\log_2 n$ checks suffice to make
$r\le\|\widetilde h_1\|/n$. At that point the strict inequality in the
check rule fails and $r$ stays fixed. If $\|\widetilde h_1\|=0$, this
already holds at initialization. In all cases $q\le\log_2 n$.

A preliminary estimate costs $Db_t\le n/t$ calls, and a fresh check costs
$Db_1\le n$ calls. Hence on every trajectory,
\begin{align*}
 N_{\mathrm{call}}
 &=\sum_{t=1}^K Db_t+qDb_1\\
 &\le n\sum_{t=1}^K\frac1t+n\log_2 n\\
 &\le n(1+\log K+\log_2 n)\\
 &\le n(1+2\lceil\log_2 T\rceil)\le T .
\end{align*}
The last line uses $K\le n\le T$ and the choice of $n$.

\smallskip\noindent
\emph{Step 2. Control all preliminary estimates and fresh checks.}
Fix one estimate at $x_{t-1}$, either a preliminary estimate with $b=b_t$
or a check with $b=b_1$. For $i=1,\ldots,D$, let $y_i$ be the mean of
block $i$ and let $\mathcal F_i$ be the history just before sampling it.
In particular, $\mathcal F_1$ is the history before this estimate.
Lemma~\ref{lem:block} gives
\[
 \mathbb E\big[\|y_i-\nabla f(x_{t-1})\|\mid\mathcal F_i\big]
 \le c_p\sigma_p b^{-(p-1)/p}.
\]
Block $i$ is bad if its error exceeds eight times this bound, i.e.,
\mbox{$\|y_i-\nabla f(x_{t-1})\|>8c_p\sigma_p b^{-(p-1)/p}$}.
Otherwise it is good. Let $B_i$ denote the event that block $i$ is bad.
If $\sigma_p=0$, then $y_i=\nabla f(x_{t-1})$ almost surely and
$\Pr(B_i\mid\mathcal F_i)=0$. For $\sigma_p>0$, conditional Markov's
inequality gives
\[
 \Pr(B_i\mid\mathcal F_i)
 \le\frac{\mathbb E\big[\|y_i-\nabla f(x_{t-1})\|\mid\mathcal F_i\big]}
          {8c_p\sigma_p b^{-(p-1)/p}}
 \le\frac18 .
\]

For odd $D$, a strict majority requires at least $j=(D+1)/2$ good
blocks. Since $D=2j-1$, falling short of this threshold means
\[
 \#\{\text{good blocks}\}\le j-1
 \quad\Longleftrightarrow\quad
 \#\{\text{bad blocks}\}\ge D-(j-1)=j .
\]
Fix indices $1\le i_1<\cdots<i_j\le D$. As in Step~2 of the proof of
Theorem~\ref{th:stream}, just before block $i_j$ is sampled we already
know whether the preceding $j-1$ selected blocks are bad. The tower
property therefore gives
\begin{align*}
 \Pr\!\left(\bigcap_{\ell=1}^j B_{i_\ell}\,\middle|\,\mathcal F_1\right)
 &=\mathbb E\!\left[
     \mathbf 1_{\bigcap_{\ell=1}^{j-1}B_{i_\ell}}
     \Pr(B_{i_j}\mid\mathcal F_{i_j})
     \,\middle|\,\mathcal F_1\right]\\
 &\le\frac18\Pr\!\left(\bigcap_{\ell=1}^{j-1}B_{i_\ell}
     \,\middle|\,\mathcal F_1\right).
\end{align*}
Conditioning next on $\mathcal F_{i_{j-1}}$ bounds the last probability
by $1/8$ times the probability for the first $j-2$ selected blocks. Repeating
down to $i_1$ bounds the probability that all $j$ selected blocks are
bad by $8^{-j}$. Taking a union bound over the $\binom Dj$ subsets gives
\[
 \Pr\bigl(\#\{\text{bad blocks}\}\ge j\mid\mathcal F_1\bigr)
 \le \binom Dj 8^{-j}\le 2^D8^{-D/2}=2^{-D/2}.
\]
On the complementary event, at least $j$ block means lie within
$8c_p\sigma_p b^{-(p-1)/p}$ of $\nabla f(x_{t-1})$. Lemma~\ref{lem:majority}
therefore gives
\[
 \|M(y_1,\ldots,y_D)-\nabla f(x_{t-1})\|
 \le 24c_p\sigma_p b^{-(p-1)/p}.
\]

For each preliminary estimate, averaging over the past gives a failure
probability of at most $2^{-D/2}$ for the displayed error bound.
For a possible check at $t$, condition on the history through the
preliminary estimate. This fixes whether the algorithm requests a fresh
batch. If it does, the new samples satisfy \eqref{ass} conditionally on
that history. Thus
\begin{align*}
 &\Pr(\text{a check occurs at }t\text{ and fails})\\
 &\quad=\mathbb E\!\left[
 \Pr(\text{check at }t\text{ occurs and fails}\mid
          \text{history before the check})\right]\\
 &\quad\le \mathbb E\!\left[\mathbf 1_{\{\text{check at }t\}}\,2^{-D/2}\right]
 \le 2^{-D/2}.
\end{align*}
There are $K$ preliminary estimates and at most $K$ possible check times.
Since $K\le T$ and $(D/2)\log 2\ge\log(2T/\delta)$ by the choice of $D$,
\[
 \Pr(\text{any estimate fails})
 \le 2K\,2^{-D/2}\le 2T\exp\bigl(-(D/2)\log 2\bigr)\le\delta .
\]

Work on the event that all estimates satisfy their bounds for the rest
of the proof. For $t\le K\le\sqrt{n/D}$ we have $n/(Dt)\ge1$, so
$b_t=\lfloor n/(Dt)\rfloor\ge n/(2Dt)$. The preliminary errors satisfy
\[
 \|\widetilde h_t-\nabla f(x_{t-1})\|
 \le 24c_p\sigma_p b_t^{-(p-1)/p}
 \le 24c_p\sigma_p(2Dt/n)^{(p-1)/p}=:E_t .
\]
The bound $E_t$ is nondecreasing in $t$. At a recorded iteration $h_t$
uses block size $b_1$, either at initialization or in a fresh check.
At all other iterations $h_t=\widetilde h_t$. Consequently,
\[
 \|h_t-\nabla f(x_{t-1})\|\le
 \begin{cases}
 E_1,&\text{if }t\text{ is recorded},\\
 E_t,&\text{otherwise}.
 \end{cases}
\]
In particular, the reverse triangle inequality gives a common accuracy
bound for every score used in the final comparison,
\[
 \bigl|\,\|h_t\|-\|\nabla f(x_{t-1})\|\,\bigr|\le E_1
 \qquad\text{for every recorded }t .
\]

\smallskip\noindent
\emph{Step 3. Bound the average gradient norm over the first $k$ updates.}
Fix $1\le k\le K$. A \emph{prefix of length $k$} consists of the first
$k$ updates of the same run. These updates query $x_0,\ldots,x_{k-1}$
and produce $x_k$. We average the gradient norms at the $k$ query points.
The algorithm always completes all $K$ updates.

Let $\rho_t=t^{-1/2}$. By \eqref{eq:adaptive-update},
\[
 x_t-x_{t-1}=-\rho_t\frac{h_t}{\max\{\rho_t,\|h_t\|\}},
 \qquad \|x_t-x_{t-1}\|\le\rho_t .
\]
Use smoothness and apply \eqref{eq:direction} with $u=\nabla f(x_{t-1})$,
$v=h_t$ and $\tau=\rho_t$. Since the update error is at most $E_t$
even on a check, we obtain
\begin{align*}
 f(x_t)-f(x_{t-1})
 &\le -\rho_t\left\langle \nabla f(x_{t-1}),
       \frac{h_t}{\max\{\rho_t,\|h_t\|\}}\right\rangle
       +\frac L2\rho_t^2\\
 &\le -\rho_t\bigl(\|\nabla f(x_{t-1})\|-2E_t-\rho_t/4\bigr)
       +\frac L2\rho_t^2 .
\end{align*}
Rearranging and summing from $t=1$ to $k$ gives
\begin{align*}
 \sum_{t=1}^k\rho_t\|\nabla f(x_{t-1})\|
 &\le f(x_0)-f(x_k)+(1/4+L/2)\sum_{t=1}^k\rho_t^2
            +2\sum_{t=1}^k\rho_t E_t\\
 &\le \Delta+(1/4+L/2)\sum_{t=1}^k\frac1t
            +2E_k\sum_{t=1}^k\frac1{\sqrt t}.
\end{align*}
Here $f(x_k)\ge f_\star$ and $E_t\le E_k$ for $t\le k$. On the left,
every weight is at least $1/\sqrt k$. On the right, comparison with
integrals gives
\[
 \sum_{t=1}^k\frac1t\le 1+\int_1^k\frac{dx}{x}=\log(ek),
 \qquad
 \sum_{t=1}^k\frac1{\sqrt t}\le\int_0^k\frac{dx}{\sqrt x}=2\sqrt k .
\]
Substituting and dividing by $\sqrt k$ yields
\begin{equation}
 \frac1k\sum_{t=1}^k\|\nabla f(x_{t-1})\|
 \le \frac{\Delta+(1/4+L/2)\log(ek)}{\sqrt{k}}+4E_k,
 \qquad 1\le k\le K .
 \label{eq:adaptive-prefix}
\end{equation}
This bound holds simultaneously for all $k$ on the event from Step~2.

\smallskip\noindent
\emph{Step 4. Compare the output with the points recorded in the first $k$ updates.}
Fix $k$ and let $j$ be the last recorded iteration with $j\le k$.
Such a $j$ exists because iteration $1$ is always recorded. The reference
value after iteration $k$ is $\|\widetilde h_j\|$. The score saved for
the final comparison is $\|h_j\|$. We first bound the reference value
using the preliminary estimates and then compare the saved scores.

If $\|\widetilde h_j\|\le\|\widetilde h_1\|/n$, the algorithm makes no
further checks. The point recorded at $j$ still participates in the
final comparison.

Now suppose $\|\widetilde h_j\|>\|\widetilde h_1\|/n$. At any skipped
iteration $t\le k$, let $r$ be the reference value just before the
decision. Since the reference value never increases,
$r\ge\|\widetilde h_j\|>\|\widetilde h_1\|/n$. The only way to skip
the check is therefore to fail the halving condition, which gives
\[
 \|\widetilde h_t\|>r/2\ge\|\widetilde h_j\|/2 .
\]
At each recorded iteration $t\le k$, the preliminary norm became the
new reference value and hence was at least $\|\widetilde h_j\|$.
Thus in this second case every preliminary norm for $t\le k$ is at
least $\|\widetilde h_j\|/2$. Combining the cases gives
\[
 \|\widetilde h_j\|\le
 \max\!\left\{2\min_{1\le t\le k}\|\widetilde h_t\|,
                     \frac{\|\widetilde h_1\|}{n}\right\}.
\]
Step~2 and monotonicity of $E_t$ give
\begin{align*}
 \min_{1\le t\le k}\|\widetilde h_t\|
 \le\frac1k\sum_{t=1}^k\|\widetilde h_t\| \le\frac1k\sum_{t=1}^k
       \bigl(\|\nabla f(x_{t-1})\|+E_t\bigr)
 \le\frac1k\sum_{t=1}^k\|\nabla f(x_{t-1})\|+E_k .
\end{align*}

The final output may be recorded after $k$. Its score is at most
$\|h_j\|$, and both scores have error at most $E_1$. The preliminary
estimate at $j$ has error at most $E_j$. Applying these three bounds
in turn yields
\begin{align*}
 \|\nabla f(\widehat x)\|
 \le \min_{t\ \mathrm{recorded}}\|h_t\|+E_1 \le \|h_j\|+E_1 \le \|\nabla f(x_{j-1})\|+2E_1 \le \|\widetilde h_j\|+E_j+2E_1 .
\end{align*}
Bounding the maximum above by the sum of its two terms and using
$E_j\le E_k$ gives
\[
 \|\nabla f(\widehat x)\|
 \le \frac2k\sum_{t=1}^k\|\nabla f(x_{t-1})\|
       +3E_k+2E_1+\frac{\|\widetilde h_1\|}{n}.
\]
Substitute \eqref{eq:adaptive-prefix}. The errors contribute at most
$2(4E_k)+3E_k+2E_1\le13E_k$, so for every $1\le k\le K$,
\[
 \|\nabla f(\widehat x)\|
 \le \frac{2\Delta+(1/2+L)\log(ek)}{\sqrt{k}}
      +13E_k+\frac{\|\widetilde h_1\|}{n}.
\]

\smallskip\noindent
\emph{Step 5. Choose $k$.}
As $k$ increases, the power $k^{-1/2}$ decreases while the estimation
term grows as $(Dk/n)^{(p-1)/p}$. Equating these two powers gives
\[
 k^{1/2+(p-1)/p}=(n/D)^{(p-1)/p}.
\]
Since $1/2+(p-1)/p=(3p-2)/(2p)$, take
\[
 k=\left\lfloor(n/D)^{2(p-1)/(3p-2)}\right\rfloor .
\]
For $1<p\le2$, the exponent lies in $(0,1/2]$. Thus $n/D\ge1$
implies $1\le k\le\lfloor\sqrt{n/D}\rfloor=K$. Applying
$z/2\le\lfloor z\rfloor\le z$ for $z\ge1$, we use the lower bound
on $k$ in the first line and the upper bound in the second to get
\begin{align*}
 k^{-1/2}
 &\le \sqrt2\,(D/n)^{(p-1)/(3p-2)},\\
 (Dk/n)^{(p-1)/p}
 &\le (D/n)^{\left(1-\frac{2(p-1)}{3p-2}\right)\frac{p-1}{p}}
   =(D/n)^{(p-1)/(3p-2)}.
\end{align*}

It remains to control the term introduced when the reference value
reaches the threshold for stopping checks. Smoothness at $x_0$ gives
$\|\nabla f(x_0)\|^2\le 2L\Delta$, as in Step~3 of the proof of
Theorem~\ref{th:stream}. Hence
\[
 \frac{\|\widetilde h_1\|}{n}
 \le\frac{\sqrt{2L\Delta}+E_1}{n}
 \le\frac{\Delta+L/2}{n}+E_k .
\]
Since $n^{-1}\le(D/n)^{(p-1)/(3p-2)}$ and $\log(ek)\le\log(en)$,
the bound in Step~4 now yields
\[
 \|\nabla f(\widehat x)\|
 \le C_p\bigl[\Delta+(1+L)\log(en)+\sigma_p\bigr]
             (D/n)^{(p-1)/(3p-2)} .
\]
Finally, $n$ is the largest power of two below or equal to
$T/(1+2\lceil\log_2 T\rceil)$, so it exceeds half this quantity and has
order $T/\log(eT)$. Only the analysis uses $p$ to choose $k$.
\end{proof}

\section*{AI Disclosure}
The author formulated the research question, proposed the key
components of the algorithm, and contributed some of the ideas
underlying the proofs. GPT-6.2 assisted with calculations, helped
work out the details of the proofs, and contributed to the writing
of the manuscript. The author takes full responsibility for the
content of this paper.

\bibliography{reference}

@inproceedings{an,
  author        = {An, W. and Liu, Y. and Shang, F. and Yu, H. and Liu, J. and Liu, H.},
  title         = {Tight high-probability bounds for nonconvex heavy-tailed scenario under weaker assumptions},
  booktitle     = {Advances in Neural Information Processing Systems},
  year          = {2025}
}

@article{arjevani,
  author        = {Arjevani, Y. and
                  Carmon, Y. and
                  Duchi, J. C. and
                  Foster, D. J. and
                  Srebro, N. and
                  Woodworth, B.},
  title         = {Lower bounds for non-convex stochastic optimization},
  journal       = {Mathematical Programming},
  volume        = {199},
  year          = {2023}
}

@inproceedings{attia,
  author        = {Attia, A. and Koren, T.},
  title         = {How free is parameter-free stochastic optimization?},
  booktitle     = {Proceedings of the 41st International Conference on Machine Learning},
  year          = {2024}
}

@inproceedings{cutkosky,
  author        = {Cutkosky, A. and Mehta, H.},
  title         = {High-probability bounds for non-convex stochastic optimization with heavy tails},
  booktitle     = {Advances in Neural Information Processing Systems},
  year          = {2021}
}

@inproceedings{elbajdali,
  author        = {El Bajdali, A. and Shamir, O. and Horv{\'a}th, S. and Gorbunov, E.},
  title         = {Median-of-means under structured heavy-tailed noise: high-probability bounds for clipped stochastic optimization},
  booktitle     = {Advances in Neural Information Processing Systems},
  year          = {2026}
}

@article{ghadimi,
  author        = {Ghadimi, S. and Lan, G.},
  title         = {Stochastic first- and zeroth-order methods for nonconvex stochastic programming},
  journal       = {SIAM Journal on Optimization},
  volume        = {23},
  number        = {4},
  year          = {2013}
}

@inproceedings{gdg,
  author        = {Gorbunov, E. and Danilova, M. and Gasnikov, A.},
  title         = {Stochastic optimization with heavy-tailed noise via accelerated gradient clipping},
  booktitle     = {Advances in Neural Information Processing Systems},
  year          = {2020},
  note          = {Supplement, Theorem G.1}
}

@misc{spectra,
  author        = {G{\"u}rb{\"u}zbalaban, M. and Kutbay, M. A. and Aybat, N. S.},
  title         = {{SPECTRA}: Stochastic proximal-gradient with explicit certification for stationarity, restarts, and adaptivity},
  howpublished  = {arXiv:2612.46784v1},
  year          = {2026}
}

@inproceedings{holland,
  author        = {Holland, M.},
  title         = {Robustness and scalability under heavy tails, without strong convexity},
  booktitle     = {Proceedings of the 24th International Conference on Artificial Intelligence and Statistics},
  year          = {2021}
}

@article{hsu,
  author        = {Hsu, D. and Sabato, S.},
  title         = {Loss minimization and parameter estimation with heavy tails},
  journal       = {JMLR},
  volume        = {17},
  year          = {2016}
}

@inproceedings{hubler,
  author        = {H{\"u}bler, F. and Fatkhullin, I. and He, N.},
  title         = {From gradient clipping to normalization for heavy tailed {SGD}},
  booktitle     = {Proceedings of the 28th International Conference on Artificial Intelligence and Statistics},
  year          = {2025}
}

@misc{jiang,
  author        = {Jiang, W.},
  title         = {Adaptive variance reduction under heavy-tailed gradient noise},
  howpublished  = {arXiv:2612.48054v1},
  year          = {2026}
}

@inproceedings{khah,
  author        = {Khah, S. V. and
                  Chezhegov, S. and
                  Farahmand, S. and
                  Horv{\'a}th, S. and
                  Gorbunov, E.},
  title         = {Differentially private clipped-{SGD}: High-probability convergence with arbitrary clipping level},
  booktitle     = {Proceedings of the 29th International Conference on Artificial Intelligence and Statistics},
  year          = {2026}
}

@inproceedings{koloskova,
  author        = {Koloskova, A. and Hendrikx, H. and Stich, S. U.},
  title         = {Revisiting gradient clipping: Stochastic bias and tight convergence guarantees},
  booktitle     = {Proceedings of the 40th International Conference on Machine Learning},
  year          = {2023}
}

@inproceedings{liu,
  author        = {Liu, Z. and Zhou, Z.},
  title         = {Nonconvex stochastic optimization under heavy-tailed noises: Optimal convergence without gradient clipping},
  booktitle     = {Proceedings of the 13th International Conference on Learning Representations},
  year          = {2025}
}

@article{minsker,
  author        = {Minsker, S.},
  title         = {Geometric median and robust estimation in {Banach} spaces},
  journal       = {Bernoulli},
  volume        = {21},
  number        = {4},
  year          = {2015}
}

@misc{minsker23,
  author        = {Minsker, S.},
  title         = {Efficient median of means estimator},
  howpublished  = {arXiv:2305.18681},
  year          = {2023}
}

@misc{nekrasova,
  author        = {Nekrasova, A. and
                  Sidorov, M. and
                  Chezhegov, S. and
                  Gasnikov, A. and
                  Preobrazhenskaia, M. and
                  Preobrazhensky, I. and
                  Gorbunov, E.},
  title         = {Weak-{$L^\alpha$} noise, strong guarantees: Gradient clipping under affine heavy tails},
  howpublished  = {arXiv:2610.28107},
  year          = {2026}
}

@book{ny,
  author        = {Nemirovsky, A. S. and Yudin, D. B.},
  title         = {Problem complexity and method efficiency in optimization},
  publisher     = {Wiley},
  year          = {1983}
}

@inproceedings{nguyen,
  author        = {Nguyen, T. D. and Nguyen, T. H. and Ene, A. and Nguyen, H.},
  title         = {Improved convergence in high probability of clipped gradient methods with heavy tailed noise},
  booktitle     = {Advances in Neural Information Processing Systems},
  year          = {2023}
}

@inproceedings{pascanu,
  author        = {Pascanu, R. and Mikolov, T. and Bengio, Y.},
  title         = {On the difficulty of training recurrent neural networks},
  booktitle     = {Proceedings of the 30th International Conference on Machine Learning},
  year          = {2013}
}

@inproceedings{puchkin,
  author        = {Puchkin, N. and Gorbunov, E. and Kutuzov, N. and Gasnikov, A.},
  title         = {Breaking the heavy-tailed noise barrier in stochastic optimization problems},
  booktitle     = {Proceedings of the 27th International Conference on Artificial Intelligence and Statistics},
  year          = {2024}
}

@article{schaipp,
  author        = {Schaipp, F. and Garrigos, G. and {\c S}im{\c s}ekli, U. and Gower, R. M.},
  title         = {Tracking the median of gradients with a stochastic proximal point method},
  journal       = {TMLR},
  year          = {2025}
}

@inproceedings{simsekli,
  author        = {Simsekli, U. and Sagun, L. and Gurbuzbalaban, M.},
  title         = {A tail-index analysis of stochastic gradient noise in deep neural networks},
  booktitle     = {Proceedings of the 36th International Conference on Machine Learning},
  year          = {2019}
}

@article{tropp,
  author        = {Tropp, J. A.},
  title         = {Freedman's inequality for matrix martingales},
  journal       = {Electronic Communications in Probability},
  volume        = {16},
  year          = {2011}
}

@misc{longtails,
  author        = {Tyurin, A. and Pham, Q. and Khrulkov, V. and Oseledets, I.},
  title         = {{LongTails}: Automated research in optimization},
  howpublished  = {arXiv:2611.13872},
  year          = {2026},
  note          = {Lean result on parameter-free heavy-tailed stationarity}
}

@misc{vukovic,
  author        = {Vukovic, M. and Jakovetic, D.},
  title         = {Robust stochastic first order methods in heavy-tailed noise via medoid mini-batch gradient sampling},
  howpublished  = {arXiv:2605.07634v3},
  year          = {2026}
}

@inproceedings{zhangattention,
  author        = {Zhang, J. and
                  Karimireddy, S. P. and
                  Veit, A. and
                  Kim, S. and
                  Reddi, S. and
                  Kumar, S. and
                  Sra, S.},
  title         = {Why are adaptive methods good for attention models?},
  booktitle     = {Advances in Neural Information Processing Systems},
  year          = {2020}
}

\clearpage
\appendix

\section{Conditional moment and concentration bounds}\label{app:tools}

\begin{lemma}[Error of a block mean]\label{lem:block}
Let $\mathcal F_0\subseteq\cdots\subseteq\mathcal F_m$ be the history of
a block of $m$ oracle calls. For each $i=1,\ldots,m$, suppose $\xi_i$ is
$\mathcal F_i$-measurable and satisfies
\[
 \mathbb E[\xi_i\mid\mathcal F_{i-1}]=0,\qquad
 \mathbb E[\|\xi_i\|^p\mid\mathcal F_{i-1}]\le\sigma_p^p,
 \qquad 1<p\le2 .
\]
Then
\begin{align*}
 \mathbb E\!\left[\left\|\frac1m\sum_{i=1}^m\xi_i\right\|^p
       \,\middle|\,\mathcal F_0\right]&\le C_p\sigma_p^p m^{1-p},\\
 \mathbb E\!\left[\left\|\frac1m\sum_{i=1}^m\xi_i\right\|
       \,\middle|\,\mathcal F_0\right]&\le c_p\sigma_p m^{-(p-1)/p},
\end{align*}
where $C_p=3^p+p\,2^{p-1}\le13$ and $c_p=C_p^{1/p}$.
\end{lemma}
\begin{proof}
\emph{Step 1. Bound the change in the $p$th power of the norm.}
For any Euclidean vectors $u,w$, we claim that
\begin{equation}\label{eq:block-taylor}
 \|u+w\|^p\le\|u\|^p+p\|u\|^{p-2}\langle u,w\rangle+C_p\|w\|^p .
\end{equation}
We interpret the linear term as zero when $u=0$. The point of keeping
this term is that its conditional expectation will vanish in Step~2.
If $w=0$, the inequality holds with equality.

\smallskip\noindent
\emph{Case $\|w\|\ge\|u\|/2$.}
Here $\|u\|\le2\|w\|$ and the triangle inequality gives
$\|u+w\|\le3\|w\|$. Dropping $-\|u\|^p$ and using \mbox{Cauchy-Schwarz},
we obtain
\begin{align*}
 \|u+w\|^p-\|u\|^p-p\|u\|^{p-2}\langle u,w\rangle
 &\le \|u+w\|^p+p\|u\|^{p-1}\|w\|\\
 &\le (3^p+p\,2^{p-1})\|w\|^p .
\end{align*}

\smallskip\noindent
\emph{Case $0<\|w\|<\|u\|/2$.}
Since $p/2\le1$, the function $s\mapsto s^{p/2}$ is concave on
$[0,\infty)$. Its graph lies below its tangent at every $x>0$, so
\[
 y^{p/2}\le x^{p/2}+\frac p2 x^{p/2-1}(y-x)
 \qquad (y\ge0).
\]
Take $x=\|u\|^2$ and $y=\|u+w\|^2$. Expanding the square gives
$y-x=2\langle u,w\rangle+\|w\|^2$. Substitution yields
\[
 \|u+w\|^p\le\|u\|^p+p\|u\|^{p-2}\langle u,w\rangle
                +\frac p2\|u\|^{p-2}\|w\|^2 .
\]
Since $2-p\ge0$ and $\|w\|/\|u\|<1$, the last term satisfies
\[
 \frac p2\|u\|^{p-2}\|w\|^2
 =\frac p2\left(\frac{\|w\|}{\|u\|}\right)^{2-p}\|w\|^p
 \le\|w\|^p\le C_p\|w\|^p .
\]
This proves \eqref{eq:block-taylor} in both cases.

\smallskip\noindent
\emph{Step 2. Sum the conditional moment bounds.}
Let $S_0=0$ and $S_i=\sum_{j=1}^i\xi_j$.
Apply \eqref{eq:block-taylor} with $u=S_{i-1}$ and $w=\xi_i$.
Given $\mathcal F_{i-1}$, the vector $S_{i-1}$ is fixed, so
\[
 \mathbb E\big[\langle S_{i-1},\xi_i\rangle\mid\mathcal F_{i-1}\big]
 =\big\langle S_{i-1},\mathbb E[\xi_i\mid\mathcal F_{i-1}]\big\rangle=0 .
\]
The entire linear term therefore has conditional mean zero. The remaining
terms give
\begin{align*}
 \mathbb E[\|S_i\|^p\mid\mathcal F_{i-1}]
 &\le \|S_{i-1}\|^p+C_p\,\mathbb E[\|\xi_i\|^p\mid\mathcal F_{i-1}]\\
 &\le \|S_{i-1}\|^p+C_p\sigma_p^p .
\end{align*}
Conditioning again on $\mathcal F_0$ and using the tower property gives
\[
 \mathbb E[\|S_i\|^p\mid\mathcal F_0]
 -\mathbb E[\|S_{i-1}\|^p\mid\mathcal F_0]\le C_p\sigma_p^p .
\]
Summing over $i=1,\ldots,m$ cancels the intermediate terms. Since
$S_0=0$, we obtain $\mathbb E[\|S_m\|^p\mid\mathcal F_0]\le mC_p\sigma_p^p$.
Dividing by $m^p$ proves the first bound. Conditional Jensen's inequality
then gives
\[
 \mathbb E\!\left[\left\|\frac{S_m}{m}\right\|\,
            \middle|\,\mathcal F_0\right]
 \le\left(\mathbb E\!\left[\left\|\frac{S_m}{m}\right\|^p
             \,\middle|\,\mathcal F_0\right]\right)^{1/p}
 \le C_p^{1/p}\sigma_p m^{-(p-1)/p}.
\]
\end{proof}

\begin{lemma}[Two maximal inequalities]\label{lem:maximal}
Let $\mathcal F_t$ be the history just before observation $t$ and write
$\mathbb E_t[\cdot]=\mathbb E[\cdot\mid\mathcal F_t]$. The observations $Y_t$
and $Z_t$ below are $\mathcal F_{t+1}$-measurable. Fix $0<\eta<1$.

\smallskip\noindent
\textup{(i)} If $0\le Y_t\le b$ almost surely for a deterministic $b\ge0$,
then with probability at least $1-\eta$,
\[
 \sum_{t<k}Y_t\le(e-1)\sum_{t<k}\mathbb E_tY_t+b\log(1/\eta)
 \qquad\text{for every }k\ge1 .
\]

\smallskip\noindent
\textup{(ii)} Suppose the real increments $Z_t$ satisfy
$\mathbb E_tZ_t=0$, $Z_t\le b$ almost surely and
$\sum_{t<T}\mathbb E_t Z_t^2\le v$ almost surely for deterministic
$b,v\ge0$. Then with probability at least $1-\eta$,
\[
 \max_{k\le T}\sum_{t<k}Z_t
    \le\sqrt{2v\log(1/\eta)}+2b\log(1/\eta).
\]
Both statements remain valid if each observation is multiplied by an
indicator known before that observation.
\end{lemma}
\begin{proof}
\emph{Part (i). Control the sum of nonnegative observations.}
If $b=0$, every $Y_t$ is zero almost surely. Assume $b>0$.
We first bound the conditional exponential moment of one observation.
For $0\le s\le1$, convexity gives $e^s\le (1-s)e^0+se^1=1+(e-1)s$.
Taking $s=Y_t/b$ and using $1+x\le e^x$ gives
\[
 \mathbb E_t e^{Y_t/b}
 \le 1+\frac{e-1}{b}\mathbb E_tY_t
 \le \exp\!\left(\frac{e-1}{b}\mathbb E_tY_t\right).
\]
To accumulate these bounds, define
\[
 M_k=\exp\!\left(\frac1b\sum_{t<k}
                  \big[Y_t-(e-1)\mathbb E_tY_t\big]\right).
\]
This process is nonnegative and $M_0=1$. Both $M_k$ and
$\mathbb E_kY_k$ are known given $\mathcal F_k$. Factoring out the
terms known at time $k$, we obtain
\[
 \mathbb E_k M_{k+1}
 =M_k\exp\!\left(-\frac{e-1}{b}\mathbb E_kY_k\right)
     \mathbb E_k e^{Y_k/b}\le M_k .
\]
Thus $M_k$ is a nonnegative supermartingale.

\smallskip\noindent
\emph{Why the bound holds simultaneously for every $k$.}
If the inequality in part~(i) fails at any $k$, then $M_k>1/\eta$.
We bound the probability that $M_k$ ever reaches $1/\eta$.
Let $\nu$ be the first such index, with $\nu=\infty$ if there is
no crossing. Stop the process at $\nu$, so that its value at time $k$
is $M_{\min\{k,\nu\}}$. By time $k$ we know whether the crossing
has occurred. Consequently,
\[
 \mathbb E_k M_{\min\{k+1,\nu\}}
 =
 \begin{cases}
  M_\nu,&\nu\le k,\\
  \mathbb E_k M_{k+1},&\nu>k
 \end{cases}
 \ \le M_{\min\{k,\nu\}} .
\]
The stopped value stays fixed in the first case. In the second,
$\mathbb E_k M_{k+1}\le M_k$ by the supermartingale property.
Taking expectations and iterating from $M_0=1$ gives
$\mathbb E M_{\min\{n,\nu\}}\le1$ for every finite $n$.
On $\{\nu\le n\}$ the stopped value is at least $1/\eta$,
and elsewhere it is nonnegative. Hence
\[
 \frac{1}{\eta}\Pr(\nu\le n)
 \le \mathbb E M_{\min\{n,\nu\}}\le1 .
\]
Letting $n\to\infty$ gives $\Pr(\nu<\infty)\le\eta$.
On the complementary event, $M_k<1/\eta$ for all $k$. Taking
logarithms and multiplying by $b$ proves part~(i).

\smallskip\noindent
\emph{Part (ii). Control the maximum of the martingale sums.}
If $b=0$, each $Z_t$ is nonpositive with conditional mean zero.
If $v=0$, each conditional second moment is zero. In either case
$Z_t=0$ almost surely for all $t<T$. Now suppose $b,v>0$.
Write
\[
 S_k=\sum_{t<k}Z_t,\qquad V_k=\sum_{t<k}\mathbb E_tZ_t^2 .
\]
The conditional mean assumption makes $S_k$ a martingale, and $V_k$
is its accumulated conditional variance. For any $s>0$, the scalar
maximal Freedman inequality \citep[Theorem~1.1]{tropp} gives
\[
 \Pr\bigl(\exists\,k\le T\text{ with }S_k\ge s
                  \text{ and }V_k\le v\bigr)
 \le \exp\!\left(-\frac{s^2}{2(v+bs/3)}\right).
\]
Since $V_k\le V_T\le v$ almost surely, the event on the left is
$\{\max_{k\le T}S_k\ge s\}$ up to a null event. Thus a single
application of the inequality controls every partial sum.

To make the right-hand side at most $\eta$, set $u=\log(1/\eta)$.
It suffices to choose $s$ so that $s^2\ge 2u(v+bs/3)$.
For $s=\sqrt{2vu}+2bu$, factoring the difference of squares gives
\begin{align*}
 s^2-2vu
 &=(s-\sqrt{2vu})(s+\sqrt{2vu})\\
 &=2bu(s+\sqrt{2vu})\ge 2bus/3 .
\end{align*}
This proves the required inequality, so the failure probability is
at most $e^{-u}=\eta$.

\smallskip\noindent
\emph{Keeping only selected observations.}
Let $I_t\in\{0,1\}$ be known given $\mathcal F_t$. For part~(i),
$0\le I_tY_t\le b$ and $\mathbb E_t[I_tY_t]=I_t\mathbb E_tY_t$.
For part~(ii), $I_tZ_t\le b$ and $I_t^2=I_t$, so
\[
 \mathbb E_t[I_tZ_t]=I_t\mathbb E_t Z_t=0,\qquad
 \mathbb E_t[(I_tZ_t)^2]=I_t\mathbb E_t Z_t^2\le\mathbb E_t Z_t^2 .
\]
Summing the second inequality shows that the same variance bound $v$
applies to the selected increments.
\end{proof}

\section{Proof of Theorem~\ref*{th:B}}\label{app:proof-descent}

\begin{proof}
\emph{Step 1. Bound the conditional second moment of the clipped sample.}
Condition on the history just before the query at $x_t$. The clipped sample
$v_t=\cP_\tau(g_t)$ is random, while the clipped true gradient
$u_t=\cP_\tau(\nabla f(x_t))$ is fixed. Nonexpansiveness of Euclidean
projection and the diameter of the ball give
\[
 \|v_t-u_t\|\le\|g_t-\nabla f(x_t)\|=\|\xi_t\|,
 \qquad \|v_t-u_t\|\le2\tau.
\]
The squared distance is therefore at most
$\min\{\|\xi_t\|,2\tau\}^2\le(2\tau)^{2-p}\|\xi_t\|^p$.
Taking conditional expectations and using \eqref{ass} gives
\[
 \mathbb E_t\|v_t-u_t\|^2
 \le (2\tau)^{2-p}\mathbb E_t\|\xi_t\|^p
 \le (2\tau)^{2-p}\sigma_p^p=:V .
\]
Centering $v_t$ at its conditional mean gives the identity
\[
 \mathbb E_t\|v_t-u_t\|^2
 =\mathbb E_t\|v_t-\mathbb E_t v_t\|^2+\|\mathbb E_t v_t-u_t\|^2 .
\]
The cross term vanishes because $\mathbb E_t(v_t-\mathbb E_t v_t)=0$.
In particular, $\mathbb E_t\|v_t-\mathbb E_t v_t\|^2\le V$.
For the uncentered moment, use
$\|u_t\|^2=\min\{\|\nabla f(x_t)\|^2,\tau^2\}\le Q(\|\nabla f(x_t)\|)$
and decompose $v_t=u_t+(v_t-u_t)$ to obtain
\begin{equation}\label{eq:clipped-second}
 \mathbb E_t\|v_t\|^2
 \le 2\|u_t\|^2+2\mathbb E_t\|v_t-u_t\|^2
 \le 2Q(\|\nabla f(x_t)\|)+2V .
\end{equation}

\smallskip\noindent\emph{Step 2. Lower bound the cross term.}
We bound $\langle\nabla f(x_t),\mathbb E_t v_t\rangle$ by controlling
the clipping bias when the true gradient lies well inside the ball.
For larger gradients, we compare the two projections directly.

\smallskip\noindent\emph{Case $\|\nabla f(x_t)\|\le\tau/2$.}
If $\|\xi_t\|\le\tau/2$, then
$\|g_t\|\le\|\nabla f(x_t)\|+\|\xi_t\|\le\tau$, so $v_t=g_t$.
Even when clipping occurs, $\nabla f(x_t)$ is feasible in the projection problem.
Consequently $\|g_t-v_t\|\le\|g_t-\nabla f(x_t)\|=\|\xi_t\|$.
Using $\mathbb E_t g_t=\nabla f(x_t)$ and conditional Jensen's inequality gives
\begin{align*}
 \|\mathbb E_t v_t-\nabla f(x_t)\|
 &=\|\mathbb E_t(v_t-g_t)\|
 \le\mathbb E_t\|v_t-g_t\|\\
 &\le\mathbb E_t\!\left[\|\xi_t\|
       \mathbf 1_{\{\|\xi_t\|>\tau/2\}}\right]\\
 &\le (2/\tau)^{p-1}\mathbb E_t\|\xi_t\|^p
 \le (2/\tau)^{p-1}\sigma_p^p .
\end{align*}
On the indicated event, multiplying $\|\xi_t\|$ by
$(2\|\xi_t\|/\tau)^{p-1}\ge1$ gives the bound in the last line.
Subtracting and adding $\nabla f(x_t)$ in the second argument of the
inner product, then applying \mbox{Cauchy-Schwarz}, yields
\begin{align*}
 \langle\nabla f(x_t),\mathbb E_t v_t\rangle
 &\ge \|\nabla f(x_t)\|^2
      -\|\nabla f(x_t)\|\,\|\mathbb E_t v_t-\nabla f(x_t)\|\\
 &\ge \tfrac34\|\nabla f(x_t)\|^2
      -(2/\tau)^{2(p-1)}\sigma_p^{2p}\\
 &\ge \tfrac34 Q(\|\nabla f(x_t)\|)
      -4\sigma_p^{2p}\tau^{-2(p-1)} .
\end{align*}
The second line uses $xy\le x^2/4+y^2$. The last line follows from
$2^{2(p-1)}\le4$ and $Q(\|\nabla f(x_t)\|)=\|\nabla f(x_t)\|^2$ in this case.

\smallskip\noindent\emph{Case $\|\nabla f(x_t)\|>\tau/2$.}
The true gradient may now lie outside the ball. Its projection $u_t$ is
always feasible, so optimality of $v_t$ gives
\[
 \|g_t-v_t\|^2\le\|g_t-u_t\|^2
 \quad\Longrightarrow\quad
 \langle g_t,v_t-u_t\rangle
 \ge\tfrac12\big(\|v_t\|^2-\|u_t\|^2\big).
\]
We cancel $\|g_t\|^2$ \emph{before} taking expectations because
$\mathbb E_t\|g_t\|^2$ may be infinite when $p<2$.
Substituting $g_t=\nabla f(x_t)+\xi_t$ then gives
\[
 \langle\nabla f(x_t),v_t-u_t\rangle
 \ge \tfrac12(\|v_t\|^2-\|u_t\|^2)-\langle\xi_t,v_t-u_t\rangle.
\]
Since $\langle\nabla f(x_t),u_t\rangle=Q(\|\nabla f(x_t)\|)$, conditioning gives
\begin{align*}
 \langle\nabla f(x_t),\mathbb E_t v_t\rangle
 &\ge Q(\|\nabla f(x_t)\|)
     +\tfrac12\big(\mathbb E_t\|v_t\|^2-\|u_t\|^2\big)
     -\mathbb E_t\langle\xi_t,v_t-u_t\rangle\\
 &\ge \tfrac12 Q(\|\nabla f(x_t)\|)
     -\mathbb E_t\langle\xi_t,v_t-u_t\rangle .
\end{align*}
Here we dropped the nonnegative second moment and used
$\|u_t\|^2\le Q(\|\nabla f(x_t)\|)$. The noise term need not vanish because $v_t$ depends on $\xi_t$. By Step~1,
\begin{align*}
 \langle\xi_t,v_t-u_t\rangle
 &\le\|\xi_t\|\min\{\|\xi_t\|,2\tau\}\\
 &\le(2\tau)^{2-p}\|\xi_t\|^p .
\end{align*}
Indeed, when $\|\xi_t\|\le2\tau$, bound $\|\xi_t\|^{2-p}$ by
$(2\tau)^{2-p}$. When $\|\xi_t\|>2\tau$, use
$(2\tau)^{p-1}\le\|\xi_t\|^{p-1}$. Taking conditional expectations gives
\[
 \langle\nabla f(x_t),\mathbb E_t v_t\rangle
 \ge\tfrac12 Q(\|\nabla f(x_t)\|)-V .
\]
To recover the same power of $\tau$ as in the first case, use the fact that
both $\|\nabla f(x_t)\|^2$ and $\tau\|\nabla f(x_t)\|$ exceed $\tau^2/4$.
Their minimum therefore exceeds $\tau^2/4$. Applying Young's inequality to
$\sqrt{Q(\|\nabla f(x_t)\|)}$ and $V/\sqrt{Q(\|\nabla f(x_t)\|)}$ gives
\begin{align*}
 V&\le \tfrac14Q(\|\nabla f(x_t)\|)+\frac{V^2}{Q(\|\nabla f(x_t)\|)}
 \le \tfrac14Q(\|\nabla f(x_t)\|)+\frac{4V^2}{\tau^2},\\
 \frac{4V^2}{\tau^2}
 &= 2^{6-2p}\sigma_p^{2p}\tau^{-2(p-1)}
 \le 16\sigma_p^{2p}\tau^{-2(p-1)} .
\end{align*}
Subtracting this upper bound on $V$ leaves at least a quarter of
$Q(\|\nabla f(x_t)\|)$ before the bias term. Both cases now give
\begin{equation}\label{eq:align}
 \langle\nabla f(x_t),\mathbb E_t v_t\rangle
 \ge \tfrac14 Q(\|\nabla f(x_t)\|)-16\sigma_p^{2p}\tau^{-2(p-1)} .
\end{equation}

\smallskip\noindent\emph{Step 3. Bound the cumulative descent for every $k\le T$.}
The update uses $v_t$, whereas \eqref{eq:align} controls its conditional mean.
To isolate the fluctuation, write
\[
 Z_t=\langle\nabla f(x_t),\mathbb E_t v_t-v_t\rangle .
\]
Since $x_t$ is known before the query, $\mathbb E_t Z_t
=\langle\nabla f(x_t),\mathbb E_t v_t-\mathbb E_t v_t\rangle=0$.
Thus the partial sums of $Z_t$ form a martingale, even though clipping
can bias the gradient estimate. Smoothness gives
\begin{align*}
 f(x_{t+1})-f(x_t)
 &\le -\alpha\langle\nabla f(x_t),v_t\rangle
           +\tfrac12 L\alpha^2\|v_t\|^2\\
 &=-\alpha\langle\nabla f(x_t),\mathbb E_t v_t\rangle
           +\alpha Z_t+\tfrac12 L\alpha^2\|v_t\|^2\\
 &\le-\tfrac\alpha4Q(\|\nabla f(x_t)\|)
      +16\alpha\sigma_p^{2p}\tau^{-2(p-1)}
      +\alpha Z_t+\tfrac12 L\alpha^2\|v_t\|^2 ,
\end{align*}
where the last line uses \eqref{eq:align}. Sum over $0\le t<k$.
The objective differences telescope, and the bias bound accumulates at
most $T$ times. On every trajectory and for each $k\le T$,
\begin{align*}
 &f(x_k)-f_\star+\frac\alpha4\sum_{t<k}Q(\|\nabla f(x_t)\|)\\
 &\qquad\le \Delta+16\alpha T\sigma_p^{2p}\tau^{-2(p-1)}
     +\alpha\sum_{t<k} Z_t
     +\frac{L\alpha^2}{2}\sum_{t<k}\|v_t\|^2 .
\end{align*}

We first bound the sum $\sum_{t<k}\|v_t\|^2$ in the last term.
Using only $\|v_t\|^2\le\tau^2$ would give $T\tau^2$ for this sum.
Instead, the first part of
Lemma~\ref{lem:maximal} uses the conditional second moments in
\eqref{eq:clipped-second}. Apply it with $Y_t=\|v_t\|^2$, $b=\tau^2$
and $\eta=\delta/2$. With probability at least $1-\delta/2$,
simultaneously for every $k\le T$,
\begin{align*}
 \sum_{t<k}\|v_t\|^2
 &\le (e-1)\sum_{t<k}\mathbb E_t\|v_t\|^2
      +\tau^2\log(2/\delta)\\*
 &\le 2(e-1)\sum_{t<k}Q(\|\nabla f(x_t)\|)
      +2(e-1)TV+\tau^2\ell .
\end{align*}
This inequality holds for all $k\le T$ on the same event. We can
therefore apply it at the first crossing time in Step~4 without a
union bound over the $T$ possible crossing times.

Multiplying by $L\alpha^2/2$ and moving the sum involving $Q$ to the
left leaves the coefficient
\[
 \frac{\alpha}{4}-(e-1)L\alpha^2
 =\alpha\bigl(\tfrac14-(e-1)L\alpha\bigr)\ge\frac{\alpha}{8}
\]
by the stepsize condition. Hence, on the same event, for all $k\le T$,
\begin{equation}\label{eq:bprefix}
 f(x_k)-f_\star+\frac\alpha8\sum_{t<k}Q(\|\nabla f(x_t)\|)
 \le A+\alpha\sum_{t<k}Z_t ,
\end{equation}
where the deterministic terms are
\[
 A=\Delta+16\alpha T\sigma_p^{2p}\tau^{-2(p-1)}
 +(e-1)L\alpha^2TV+\tfrac12 L\alpha^2\tau^2\ell .
\]

\smallskip\noindent\emph{Step 4. Control the martingale without a global gradient bound.}
Clipping bounds $v_t$, but $Z_t$ also contains $\nabla f(x_t)$.
To bound the latter, apply smoothness at a full gradient step:
\[
 f_\star\le f\!\left(x-\frac{\nabla f(x)}L\right)
 \le f(x)-\frac{1}{2L}\|\nabla f(x)\|^2 .
\]
Thus $\|\nabla f(x_t)\|^2\le2L(f(x_t)-f_\star)$. We first bound the
fluctuations up to a fixed objective level and then show that the
trajectory stays below that level.

Use the deterministic level $R$ in \eqref{eq:radius}. Retain $Z_t$ only if
$f(x_s)-f_\star\le R$ for every $0\le s\le t$, and set it to zero
otherwise. This decision is known before sampling at $x_t$.
Multiplication by its indicator therefore preserves the conditional
mean of zero. Whenever the increment is retained, both $\|v_t\|$ and
$\|\mathbb E_t v_t\|$ are at most $\tau$, so
\begin{align*}
 |Z_t|
 &\le \|\nabla f(x_t)\|\bigl(\|\mathbb E_t v_t\|+\|v_t\|\bigr)
 \le 2\tau\sqrt{2LR},\\
 \mathbb E_t Z_t^2
 &\le \|\nabla f(x_t)\|^2\,\mathbb E_t\|v_t-\mathbb E_t v_t\|^2
 \le 2LRV .
\end{align*}
The last bound uses the conditional variance estimate from Step~1.
The sum of conditional variances for the stopped process is therefore
at most $2LRTV$ on every realization.

Apply the maximal Freedman inequality in Lemma~\ref{lem:maximal} with
$b=2\tau\sqrt{2LR}$, $v=2LRTV$ and $\eta=\delta/2$.
Since $\log(2/\delta)\le\ell$, with probability at least $1-\delta/2$
the following bound holds:
\begin{align*}
 \max_{k\le T}\sum_{t<k}
 \mathbf 1_{\{\max_{0\le s\le t}(f(x_s)-f_\star)\le R\}} Z_t
 &\le \sqrt{2(2LRTV)\ell}+2(2\tau\sqrt{2LR})\ell\\*
 &= U\sqrt R ,
\end{align*}
where $U=2\sqrt{LTV\ell}+4\tau\sqrt{2L}\,\ell$.

We now verify that $R$ is large enough to control both $A$ and the
martingale term. By $(x+y)^2\le2x^2+2y^2$,
\[
 U^2=\bigl(2\sqrt{LTV\ell}+4\tau\sqrt{2L}\,\ell\bigr)^2
 \le 8LTV\ell+64L\tau^2\ell^2 .
\]
Combining this estimate with the expression for $A$ in Step~3 gives
\begin{align*}
 4(A+\alpha^2U^2)
 &\le 4\Delta+64\alpha T\sigma_p^{2p}\tau^{-2(p-1)}\\
 &\quad+\bigl(4(e-1)+32\ell\bigr)L\alpha^2TV
         +\bigl(2\ell+256\ell^2\bigr)L\alpha^2\tau^2 .
\end{align*}
Since $\ell\ge1$, we have $4(e-1)+32\ell\le39\ell$ and
$2\ell+256\ell^2\le258\ell^2$. Substituting $V=(2\tau)^{2-p}\sigma_p^p$
and comparing terms with \eqref{eq:radius} shows that for $C\ge258$,
\[
 4(A+\alpha^2U^2)\le R .
\]
In particular, $R\ge\Delta$, $A\le R/4$ and $\alpha U\sqrt R\le R/2$.

By a union bound, the stopped-sum inequality and \eqref{eq:bprefix}
hold together with probability at least $1-\delta$.

On this joint event, suppose $k\le T$ is the first index with
$f(x_k)-f_\star>R$. Since $f(x_0)-f_\star=\Delta\le R$, we have $k\ge1$.
The step from $x_{k-1}$ to $x_k$ is included in the stopped sum:
the decision at time $k-1$ uses only the points through $x_{k-1}$.
Thus all increments with $t<k$ were retained. Dropping the nonnegative
sum on the left of \eqref{eq:bprefix} gives
\[
 f(x_k)-f_\star
 \le A+\alpha\sum_{t<k}Z_t
 \le A+\alpha U\sqrt R
 \le R/4+R/2<R ,
\]
a contradiction. This proves the first inequality in \eqref{eq:localization}.
Since the trajectory stays below the chosen level, every increment is
retained. Taking $k=T$ in \eqref{eq:bprefix} and using $f(x_T)\ge f_\star$
therefore gives, on the same event,
\[
 \frac{\alpha}{8}\sum_{t<T} Q(\|\nabla f(x_t)\|)
 \le A+\alpha\sum_{t<T}Z_t
 \le A+\alpha U\sqrt R
 \le \frac{3R}{4}\le R .
\]
Multiplying by $8/(T\alpha)$ gives the second inequality
in \eqref{eq:localization} and proves the full statement.
\end{proof}

\clearpage
\section{Proof of Theorem~\ref*{th:unknown}}\label{app:proof-unknown}

\begin{proof}
Both schedules satisfy $\alpha\le T^{-1/2}$ and $\alpha\tau\le1$.
The small-budget argument in Theorem~\ref{th:known} therefore applies
to both, since their exponents of $1/T$ are bounded independently of $b$.
Assume now that $L\alpha\le1/[8(e-1)]$. Apply Theorem~\ref{th:B} to the
chosen schedule and work on the event in \eqref{eq:localization}, which
has probability at least $1-\delta$.

\smallskip\noindent\emph{Step 1. Control the effect of clipping.}
Here $R$ may grow with $T$. As in Step~2 of the proof of
Theorem~\ref{th:known}, the first bound in \eqref{eq:localization} gives
$\|\nabla f(x_t)\|\le\sqrt{2LR}$ by smoothness. Using the second bound
in \eqref{eq:localization} and then $T\alpha\le\tau^2$ gives
\begin{align*}
 \frac1T\sum_{t<T}\|\nabla f(x_t)\|^2
 &\le \frac{8R}{T\alpha}
       \max\left\{1,\frac{\sqrt{2LR}}{\tau}\right\}\\
 &\le \frac{8R}{T\alpha}
       \max\left\{1,\sqrt{\frac{2LR}{T\alpha}}\right\}.
\end{align*}
Both schedules satisfy $T\alpha\le\tau^2$, as verified below.
Dividing \eqref{eq:radius} by $T\alpha$ and absorbing the factors
depending only on $p,L,\Delta,\sigma_p$ into $C$ gives
\[
 \frac{R}{T\alpha}
 \le C\left[
 \frac1{T\alpha}+\tau^{-2(p-1)}+\ell\alpha\tau^{2-p}
                    +\frac{\ell^2\alpha\tau^2}{T}\right].
\]

\smallskip\noindent\emph{Step 2. The stepsize $\alpha=T^{-(1+2b)/3}$.}
Since $b\ge1/4$, we have $T\alpha=T^{2(1-b)/3}\le T^{2b}=\tau^2$.
Substitution gives
\begin{align*}
 \frac{R}{T\alpha}
 &\le C\left[T^{-2(1-b)/3}+T^{-2b(p-1)}
 +\ell T^{-(1-b)/3-b(p-1)}+\ell^2T^{-4(1-b)/3}\right]\\
 &\le C(1+\ell^2)T^{-2\min\{(1-b)/3,\,b(p-1)\}} .
\end{align*}
The exponent of $1/T$ in the third term is the average of the first two
exponents, and the fourth is twice the first. Thus the smaller of the
first two exponents determines the bound.

\smallskip\noindent\emph{Step 3. The stepsize $\alpha=T^{-1/2}$.}
Now $T\alpha=T^{1/2}\le T^{2b}=\tau^2$. Substitution gives
\begin{align*}
 \frac{R}{T\alpha}
 &\le C\left[T^{-1/2}+T^{-2b(p-1)}
 +\ell T^{-1/2+b(2-p)}+\ell^2T^{-3/2+2b}\right]\\
 &\le C(1+\ell^2)T^{-2\min\{b(p-1),\,1/4-b(2-p)/2\}} .
\end{align*}
Indeed, $3/2-2b\ge1/2$ and $1/2-b(2-p)\le1/2$.
The two middle terms therefore determine the rate.

\smallskip\noindent\emph{Step 4. Complete the high-probability bounds.}
In both cases all exponents of $1/T$ are nonnegative. Hence
$R/(T\alpha)\le C(1+\ell^2)$, so the maximum in Step~1 is at most
$C(1+\ell)$. Inserting the full bound from Step~2 or Step~3 into the
remaining factor proves \eqref{eq:grid-rate} or \eqref{eq:fixed-rate},
respectively.
\end{proof}

\end{document}